\documentclass[11pt,reqno,a4paper]{amsart}
\usepackage[T1]{fontenc}
\usepackage{lmodern,amsmath,amssymb,amsthm,booktabs}
\usepackage[expansion=false]{microtype}
\usepackage[a4paper,textwidth=156mm,textheight=239mm,headsep=7mm,headheight=14pt]{geometry}
\usepackage{tikz}
\usepackage[hidelinks,
  pdftitle={Lattice width and Nahm's conjecture in rank two},
  pdfauthor={Honghuai Fang},
  pdfkeywords={Nahm sums, Bloch group, dilogarithm, lattice width, modular functions}]{hyperref}
\newtheorem{thm}{Theorem}[section]
\newtheorem{lem}[thm]{Lemma}
\newtheorem{prop}[thm]{Proposition}
\newtheorem{cor}[thm]{Corollary}
\theoremstyle{remark}

\newcommand{\Q}{\mathbb Q}
\newcommand{\Z}{\mathbb Z}
\newcommand{\C}{\mathbb C}
\newcommand{\R}{\mathbb R}
\newcommand{\HH}{\mathbb H}
\newcommand{\D}{D_{\rm BW}}
\newcommand{\VV}{\mathcal V}
\newcommand{\LL}{\mathcal L}
\newcommand{\BB}{\mathcal B}
\newcommand{\PP}{\mathcal P}
\newcommand{\one}{\mathbf 1}
\newcommand{\T}{^{\mathsf t}}
\newcommand{\ii}{\mathrm i}
\newcommand{\eps}{\varepsilon}
\newcommand{\Mt}[3]{\left(\begin{smallmatrix}#1&#2\\#2&#3\end{smallmatrix}\right)}
\newcommand{\arx}[1]{\mbox{\href{https://arxiv.org/abs/#1}{arXiv:#1}}}
\newcommand{\doiTitle}[2]{\href{https://doi.org/#1}{\emph{#2}}}
\DeclareMathOperator{\conv}{conv}
\DeclareMathOperator{\diag}{diag}
\DeclareMathOperator{\Int}{int}
\DeclareMathOperator{\CT}{CT}
\DeclareMathOperator{\width}{width}
\allowdisplaybreaks[2]
\numberwithin{equation}{section}
\title[Nahm's conjecture in rank two]{Lattice width and Nahm's conjecture in rank two}
\author{Honghuai Fang}
\address{Institute for Theoretical Sciences, Westlake University, Hangzhou, China}
\email{fanghonghuai@westlake.edu.cn}
\date{}
\begin{document}
\begin{abstract}
We prove that
if every solution of the Nahm equations of a positive definite
symmetric rational $2\times2$ matrix gives a torsion element of the
Bloch group, then the Nahm sum of the matrix is a nonzero modular function. We classify all matrices satisfying the torsion condition,
recovering Zagier's list in the non-diagonal case. To any non-diagonal
matrix $A$ we associate two lattice triangles of equal area. Vanishing
of the sum of the Bloch--Wigner dilogarithms at every solution forces
the Minkowski sum of the triangles
to have lattice width at most three, and this bound is sharp. The proof
uses the first variation of the volume of two ideal tetrahedra on a
slice of the space of angles. A direction of small width then reduces
the classification to equations in one variable. We give explicit modular
shifts for every matrix on the list and a parity identity relating two
of the inverse matrices to their complementary parameters.
\end{abstract}
\maketitle

\section{Introduction}\label{intro}

For $\tau\in\HH$ put $q=e^{2\pi\ii\tau}$ and $q^x=e^{2\pi\ii x\tau}$.
Let $A$ be a positive definite symmetric rational matrix of size $r$.
The Nahm sum with shifts $B\in\Q^r$ and $C\in\Q$ is
\begin{equation}\label{nahmsum}
 F_{A,B,C}(\tau)=\sum_{n\in\Z_{\ge0}^r}
 \frac{q^{n\T An/2+B\T n+C}}{(q)_{n_1}\cdots(q)_{n_r}},
 \qquad (q)_m=\prod_{j=1}^m(1-q^j).
\end{equation}
The series converges normally on compact subsets of $\HH$.
We call the sum modular if it is invariant under a finite-index
subgroup of $\mathrm{SL}_2(\Z)$ and meromorphic at the cusps.
The Nahm equations of $A$ are, in logarithmic form,
\begin{equation}\label{eqn}
 X=\exp\ell,\qquad 1-X=\exp(A\ell),\qquad \ell\in\C^r,
\end{equation}
with exponentials taken componentwise. A solution is the point
$X=\exp\ell$. Following Zagier \cite[p.~43, after (25)]{Zag}, we use
the same logarithms $\ell_j$ in all $r$ equations. Equivalently, if
$N$ is a common denominator of the entries
of $A$, then $X$ is a solution if and only if there are
$t_j\in\C^\times$ with $t_j^N=X_j$ and $1-X_i=\prod_j t_j^{NA_{ij}}$
for all $i$. The two descriptions correspond via $t_j=e^{\ell_j/N}$.
Raising the equations to the $N$th power can introduce spurious
solutions. For $A=\diag(2,1/2)$ and $N=2$, the powered equations admit
$(e^{\pi\ii/3},(3-\sqrt5)/2)$, but $1-X_1=-X_1^2$ at this point.

There is exactly one solution in $(0,1)^r$. This distinguished solution
governs the leading exponential growth of \eqref{nahmsum} as $q\to1^-$
\cite[Lemma~2.1 and Theorem~2.1]{VZ}. Nahm related modularity to
torsion in the Bloch group \cite{Nahm}. We consider the all-solutions
formulation in \cite[pp.~43--44]{Zag} and
\cite[Conjecture~4.1]{VZ}. It asserts that there exist
rational shifts $B,C$ for which $F_{A,B,C}$ is modular if and only if
$\xi_X=\sum_i[X_i]$ is torsion for \emph{every} solution $X$ of
\eqref{eqn}. For rational $A$ we understand the torsion condition as
$\xi_X=0$ in the rational Bloch group, or equivalently as torsion
of $N\xi_X$ in the integral Bloch group.

Let $X^+$ be the unique solution of \eqref{eqn} in $(0,1)^r$ and write
$K_X=\Q(X_1,\ldots,X_r)$ for the field generated by the coordinates of
a solution $X$. Following Calegari, Garoufalidis and Zagier
\cite[\S 7.1, p.~418]{CGZ}, we distinguish three conditions on $A$.
\begin{enumerate}
 \item[\rm (a)] For every solution $X$ of \eqref{eqn}, we have
 $\xi_X=0$ in $\BB(K_X)_{\Q}$.
 \item[\rm (b)] For the distinguished solution $X^+$, we have
 $\xi_{X^+}=0$ in $\BB(K_{X^+})_{\Q}$.
 \item[\rm (c)] There exist $B\in\Q^r$ and $C\in\Q$ such that the Nahm sum
 $F_{A,B,C}$ is modular.
\end{enumerate}
Condition~(a) implies~(b) by definition. Calegari, Garoufalidis and
Zagier \cite[Theorems~1.8 and~7.5]{CGZ} proved
$\mathrm{(c)}\Rightarrow\mathrm{(b)}$ in every rank. The next theorem proves $\mathrm{(a)}\Rightarrow\mathrm{(c)}$ in rank two.
\begin{thm}\label{suff}
Let $r=2$. If every solution of \eqref{eqn} gives a torsion Bloch class,
there exist $B\in\Q^2$ and $C\in\Q$ for which $F_{A,B,C}$ is a nonzero
modular function.
\end{thm}

In rank twelve, Guo \cite[Theorem~1.1]{Guo} reports a counterexample
to this implication, a symmetric positive definite integral matrix
for which~(a) holds and~(c) fails.
Also, the converse of Theorem~\ref{suff}, $\mathrm{(c)}\Rightarrow\mathrm{(a)}$,
fails already in rank two. Write
$M(a,b,c)=\Mt{a}{b}{c}$ and interchange the coordinates in the
example of Vlasenko and Zwegers \cite[\S 4, p.~640]{VZ} to obtain
\[
 A=M(3/2,1/2,3/2),\qquad B=(-1/4,1/4)\T,\qquad C=-1/120 .
\]
Expanding both sides of
\[
 \prod_{j\ge0}(1+zq^{j+1/4})(1+zq^{j+3/4})
 =\prod_{j\ge0}(1+zq^{j/2+1/4})
\]
by Euler's identity \eqref{euler} and comparing the coefficients of $z^n$, we get
\[
 \sum_{i+j=n}\frac{q^{(i^2+j^2)/2+(j-i)/4}}{(q)_i(q)_j}
 =\frac{q^{n^2/4}}{\prod_{h=1}^n(1-q^{h/2})}.
\]
Multiplying by $q^{n^2/4+C}$ and summing over $n$ gives
$F_{A,B,C}(\tau)=F_{2,0,-1/60}(\tau/2)$, which is modular by the first
Rogers--Ramanujan identity (Section~\ref{rankonesec}). On the other hand,
$\ell=(\pi\ii/3,7\pi\ii/3)\T$ solves \eqref{eqn} with
$X_1=X_2=e^{\pi\ii/3}$. The Bloch--Wigner dilogarithm $\D$, recalled in
Section~\ref{symbols}, vanishes on torsion elements. Since
$\D(e^{\pi\ii/3})>0$, the class $\xi_X=2[e^{\pi\ii/3}]$ has infinite order.

\subsection{The classification}
From now on $r=2$. We write $A=M(a,b,c)$ and denote a solution by
$(X,Y)$. Applying $\D$, we see that the hypothesis of
Theorem~\ref{suff} implies the real condition
\begin{equation}\tag{V}\label{V}
 \D(X)+\D(Y)=0 \qquad\text{for every solution }(X,Y).
\end{equation}
We classify the matrices satisfying \eqref{V}. Put
\[
 R_a=M(a,1-a,a),\qquad H_c=M(c,1,1),\qquad
 K_d=M\bigl(1,-\tfrac12,\tfrac{1+d}{4}\bigr).
\]
\begin{thm}\label{class}
For $r=2$ the following assertions are equivalent.
\begin{enumerate}
 \item[\rm (i)] For each solution $(X,Y)$ one has $[X]+[Y]=0$ in
 $\BB(\Q(X,Y))_{\Q}$.
 \item[\rm (ii)] Condition \eqref{V} holds.
 \item[\rm (iii)] Up to interchange of the two coordinates, $A$ belongs
 to the following list.
 \begin{itemize}
 \item $\diag(s,t)$ with $s,t\in\{1/2,1,2\}$,
 \item $R_a$ with $a\in\Q$, $a>1/2$,
 \item $H_2,H_4,K_1,K_2,K_3$ or the inverse of one of these five matrices.
 \end{itemize}
\end{enumerate}
The same equivalence holds with $\BB(\overline{\Q})_{\Q}$ or
$\BB(\C)_{\Q}$ in \textup{(i)}.
\end{thm}

Zagier's Table~2 \cite[p.~47]{Zag} contains the family $R_a$ and the
five inverse pairs. To prove completeness one must control both the
numerators and the denominators of the entries of $A$. No uniform
height bound is possible, since $a$ ranges over all rationals greater
than $1/2$. Huang and Lee \cite[Theorem~1.1]{HL} treated integral
matrices for which every solution is real. This reality hypothesis is
strictly stronger than \eqref{V}. For example, $H_4$ admits solutions with
$X^2=-(1+\sqrt5)/2$, $Y=1/(1+X)$, in which both coordinates are
nonreal and the two dilogarithms cancel.

Hakimoglu-Brown \cite{HB} starts from modularity and gives a
classification of the triples $(A,B,C)$ in rank two.
Theorem~\ref{class} characterizes the matrices $A$ by the regulator
condition at every solution. For modular identities attached to
Zagier's examples, see Vlasenko and Zwegers \cite{VZ}, Wang \cite{Wa}
and Cao, Rosengren and Wang \cite{CRW}. Mizuno
\cite[Table~2 and Theorem~1.10]{Mi} obtains a sublist from periodic
$Y$-systems.

\subsection{Idea of the proof}

Our approach brings together the variational theory of angle
structures and the geometry of numbers. The variational principle goes
back to Casson and Rivin \cite{FG,Riv}, and the
relation between Nahm equations and Neumann--Zagier equations has been
developed by Garoufalidis and Zagier \cite[\S\S 6.1--6.3]{GZ}.
The new ingredient is the use of lattice width to control the existence
of interior critical points. In rank two, this leads to a uniform bound
of three on the lattice width and, consequently, to a classification of
the matrices satisfying the all-solutions torsion condition.

Suppose that $b\ne0$ and that \eqref{V} holds. Since $\D$ is positive on the upper half-plane, a single solution in
$\HH^2$ contradicts \eqref{V}. We look for such a solution by using
$\arg X/\pi$ and $-\arg(1-X)/\pi$ as coordinates, and similarly for $Y$.
Each pair ranges over an open triangle. The imaginary parts of
\eqref{eqn} require a linear projection of the product of the triangles
to land in $2\Z^2$. The projection is determined by the integral points
on the graph of $A$. The real parts require the sum of the two
tetrahedral volumes to be stationary on the corresponding fibre. Thus
a solution in $\HH^2$ is equivalent to an interior critical point on a
fibre over an even lattice point. For the analogous criterion for
hyperbolic gluing equations, see \cite[Theorem~1.2]{FG}.

The projected triangles $T_1,T_2$ have the same area, by symmetry of
$A$. If an even lattice point lies far enough inside $T_1+T_2$, its
fibre contains a point at which the total volume exceeds the maximal
volume $V_*$ of a single ideal tetrahedron. The maximum on the fibre is
then interior, because at a boundary point of the fibre one of the two
tetrahedra is degenerate. Together with the flatness theorem in the
plane, this already bounds the lattice width of $T_1+T_2$ by six. The
main difficulty in improving this bound is that an even point in the
interior of $T_1+T_2$ may still have its maximum on the boundary of the
fibre. We show that at such a maximum one point is a vertex of its
triangle and the other is an interior lattice point of the other
triangle, congruent to it modulo two. A second restriction comes from
moving the vertex along its two edges while keeping the sum fixed. Let
$g_1,g_2$ be the derivatives of the other volume, divided by $\pi$, as
the vertex moves along the two full edge vectors. Maximizing the first
variation gives $e^{g_1}+e^{g_2}\le1$, so both derivatives must be
negative. In the last case of the argument the two triangles have width
two in a common lattice direction, and for a suitable pair attaining the
largest possible boundary value, positive definiteness of $A$ forces
$g_1g_2\le0$. These restrictions improve the width bound to three
(Theorem~\ref{widththm}).

In terms of the matrix, the width bound provides $0\ne n\in\Z^2$ with
$An\in\Z^2$ and
\[
 \sum_{i=1}^2\bigl(\max\{0,(An)_i,n_i\}-\min\{0,(An)_i,n_i\}\bigr)\le3.
\]
Both summands are positive integers, so one of them equals one, which
gives a short linear relation between the four angles. Combined with
the second phase condition, it forces either $A\one=\one$, which gives
the family $R_a$, or a diagonal entry $1$ in $A$ or in $A^{-1}$
(Proposition~\ref{unit}). In the second case, after passing to the
inverse if necessary, one of the two equations can be solved for its
own variable. A more direct use of the phase conditions then shows that
the off-diagonal entry is $1$ or $-1/2$, apart from the single matrix
$H_2^{-1}$ (Lemma~\ref{coupling}). For $b=1$ the problem reduces to
rank one, while $b=-1/2$ gives the family $K_d$, for which elimination
leads to
\[
 P(t)=(1-t^2)(1-t)=e^{dw},\qquad t=e^w.
\]
Write $d=u/v$ in lowest terms. Under \eqref{V} the signs of the two
regulators force every root of $P(t)^v-t^u$ in the closed right
half-plane to be positive real. After removing these roots we obtain,
up to normalization, a polynomial with positive coefficients.
Comparison of terms through degree two forces $d\in\{1,2,3\}$.

Conversely, to show that every matrix on the list satisfies the
hypothesis we use the five-term relation directly. For instance, for
$d=1$ the map $t\mapsto(t-1)/t$ permutes the roots of the cubic, has
order three and doubles the symbol $2[t]+[t^2]$. So seven times this
symbol vanishes, and the symbol is zero in the rational Bloch group,
already over the field generated by the solution.

The elimination also has a counterpart for the $q$-series. Since $P$ is
a reciprocal polynomial of degree three, the substitution $t\mapsto1/t$
interchanges $d$ and $3-d$. Correspondingly, a shifted Nahm sum for
$K_d^{-1}$ can be written in terms of the even and odd parts of the sum
for $K_{3-d}$, with unary theta series as coefficients
(Proposition~\ref{transfer}, for $d=1,2$). For $d=3$ the complementary matrix $K_0$
is singular, and a limiting case of the $q$-Gauss sum relates $K_3^{-1}$
to $H_4^{-1}$ instead. In the end, classical single-sum identities of
Rogers--Ramanujan type suffice for all the exceptional matrices and
their inverses. Table~\ref{shifts} lists one choice of shifts for each
matrix.

\subsection*{Declaration of AI use}

While working on the weight-two cyclosyntomic regulators, we
discussed with GPT-Astra-6.3 the idea of maximizing the total volume of
two ideal tetrahedra subject to the phase equations of the rank-two
Nahm system. In an early argument developed in these discussions, the
finite part of the classification involved an exact computer check of
$13\,043$ orbits of candidate non-diagonal matrices under coordinate
exchange and inversion. The first lattice point test left $19$ orbits.
The width bound $L\le3$ in Theorem~\ref{widththm}
made it possible to replace this enumeration with the analysis of
short lattice relations in Section~\ref{shortsec}. In successive revisions
we replaced the computational steps with direct arguments. The author has verified
the contents of the paper and takes full responsibility for them.

\section{Bloch symbols and the phase lattice}\label{symbols}
\subsection{The equations and the Bloch group}

\begin{lem}\label{algebraic}
In rank two the solution set of \eqref{eqn} is finite and all its
points are algebraic.
\end{lem}
\begin{proof}
Let $Z$ be the subvariety of $(\C^\times)^2$ defined over $\Q$ by
the equations for $t_1,t_2$ in the introduction. The power map
$(t_1,t_2)\mapsto (X,Y)=(t_1^N,t_2^N)$ takes $Z$ onto the solution
set. If $Z$ has positive dimension, it contains an irreducible curve
on which one of $X,Y$, say $X$, is nonconstant. On a smooth
projective model choose a zero of $X$, with valuation $v$. Since
$v(1-X)=0$ there, the first equation gives $0=a\,v(X)+b\,v(Y)$, so
$b\ne0$ and $v(Y)\ne0$. If $v(Y)>0$, the second equation gives
$0=b\,v(X)+c\,v(Y)$ as well, contradicting the invertibility of $A$.
Hence $v(Y)<0$, and therefore $b>0$. Being nonconstant on a projective
curve, $X$ also takes the value $1$, say at a point with valuation
$v_1$. There the first equation gives $0<v_1(1-X)=b\,v_1(Y)$, so
$v_1(Y)>0$, whereas the second gives $0=c\,v_1(Y)$. This contradiction
shows that $Z$ is zero-dimensional. Being defined over $\Q$, it has
only finitely many complex points, all algebraic.
\end{proof}

For a field $F$ of characteristic zero let $\PP(F)_{\Q}$ be the
$\Q$-vector space with basis $[x]$, $x\in F\setminus\{0,1\}$, modulo the
five-term relations
\[
 [x]-[y]+[y/x]
 -[(1-x^{-1})/(1-y^{-1})]+[(1-x)/(1-y)]=0\qquad(x\ne y).
\]
Write $\partial[x]=x\wedge(1-x)$. This map kills the five-term
relations, and we put
\[
 \BB(F)_{\Q}=\ker\bigl(\partial\colon\PP(F)_{\Q}\longrightarrow
             (\textstyle\bigwedge^2 F^\times)\otimes\Q\bigr).
\]
We use the same presentation over $\Z$ for the integral groups, with
target $\bigwedge^2 F^\times$. For the rational convention in the Nahm
equations see \cite[\S 7.1, p.~417]{CGZ}. If $X$ is a solution with
coordinates in $F$, then
\[
 N\partial\xi_X=\sum_i X_i\wedge(1-X_i)^N
   =\sum_{i,j} NA_{ij}X_i\wedge X_j=0,
\]
since $(1-X_i)^N=\prod_j X_j^{NA_{ij}}$ and $A$ is symmetric.
This calculation holds integrally, so $N\xi_X$ belongs to the integral
Bloch group. By exactness of tensoring with $\Q$, it is torsion there
exactly when $\xi_X=0$ in $\BB(F)_{\Q}$. The Bloch--Wigner function
\[
 \D(z)=\Im\operatorname{Li}_2(z)+\log|z|\arg(1-z),
\]
extended continuously to $\C$ (it vanishes on $\R$), satisfies the
five-term relation \cite{Zag} and therefore induces a linear map on
$\PP(\C)_{\Q}$. This proves (i)$\Rightarrow$(ii) in all three versions
of Theorem~\ref{class}.

Replacing $A$ by $A^{-1}$ and $\ell$ by $A\ell$ transforms \eqref{eqn}
into the same system with $X$ replaced by $1-X$. Since
$\D(1-z)=-\D(z)$, condition \eqref{V} holds for $A$ if and only if it
holds for $A^{-1}$, so in the classification we may pass to the inverse
whenever convenient.

\subsection{Two triangles}
Let $\Delta=\{(x,y):x,y\ge0,\ x+y\le1\}$ and let
$\Lambda(t)=-\int_0^t\log(2\sin s)\,ds$ be the Lobachevsky function. For
$(x,y)\in\Int\Delta$ define
\begin{equation}\label{angles}
 X=e^{\pi\ii x}\frac{\sin\pi y}{\sin\pi(x+y)},\qquad
 V(x,y)=\Lambda(\pi x)+\Lambda(\pi y)+\Lambda(\pi(1-x-y)).
\end{equation}
By the sine law in the triangle with vertices $0,1,X$,
\[
 1-X=e^{-\pi\ii y}\frac{\sin\pi x}{\sin\pi(x+y)} ,
\]
so $\pi x$ and $\pi y$ are the angles of this triangle at $0$ and $1$.
Consequently \eqref{angles} maps $\Int\Delta$ bijectively onto $\HH$, with
inverse $x=\arg X/\pi$, $y=-\arg(1-X)/\pi$. The equality $V(x,y)=\D(X)$
follows by comparing differentials and letting $x\to0$ with $0<y<1$
fixed. Both sides tend to zero in this limit, and
$d\D(z)=\log|z|\,d\arg(1-z)-\log|1-z|\,d\arg z$. Geometrically, $V$ is
the volume of the ideal tetrahedron of shape $X$ \cite{FG,Zag}. Its
gradient is
\begin{equation}\label{gradient}
 \nabla V=-\pi\big(\log|1-X|,\log|X|\big).
\end{equation}
The matrix $-\pi^{-2}\nabla^2 V$ has determinant one and upper left
entry $\cot(\pi x)+\cot(\pi(1-x-y))>0$, so $V$ is strictly concave on
$\Int\Delta$. It extends continuously by zero to the boundary, and by
symmetry its maximum is attained only at the centroid. Write
$V_*=V(1/3,1/3)$. In particular $V>0$ on $\Int\Delta$, and since
$\D(\bar z)=-\D(z)$, the sign of $\D(z)$ is that of $\Im z$.

For the rest of the geometric argument we assume $b\ne0$. Let
\[
 \LL=\{(v_1,u_1,v_2,u_2)\in\Z^4:v=Au\},
\]
choose a basis of $\LL$ as the rows of a $2\times4$ matrix
$P=(p_1,p_2,p_3,p_4)$, and set $U=(p_2,p_4)$. Projection to the
$u$-coordinates maps $\LL$ isomorphically onto a sublattice of $\Z^2$
containing $N\Z^2$, so $U$ is invertible over $\Q$ and $(p_1,p_3)=UA$.
Since $\LL$ is the set of integral points of a rational plane, both
Smith invariant factors of $P$ are one. In particular $P\Z^4=\Z^2$.

Grouping the odd and even columns of $P$ gives the half-symplectic
matrix $(UA\mid U)$ of \cite[\S 6.1]{GZ}, since its columns generate
$\Z^2$ and $UAU\T$ is symmetric. The gluing equations of
Neumann and Zagier \cite{NZ} motivate this description. We use the
unsigned convention of \cite[(3.25)]{St}. In \cite[(6.1)]{GZ} the
$i$th equation carries the additional sign $(-1)^{(UAU\T)_{ii}}$.
Here the common logarithms in \eqref{eqn} determine the phase condition
directly.

For $\theta=(x,y,u,v)\T\in\Delta\times\Delta$ put $\alpha=(x,u)\T$ and
$\beta=(y,v)\T$. Then
\begin{equation}\label{phase}
 P\theta=U(A\alpha+\beta)\in 2\Z^2
 \quad\Longleftrightarrow\quad
 A(\alpha-2k)=-\beta+2l\quad\text{for some } k,l\in\Z^2 .
\end{equation}
Indeed, if $P\theta\in2\Z^2$, then, as $P\Z^4=\Z^2$, subtracting twice
an integral vector $(k_1,l_1,k_2,l_2)\T$ from $\theta$ gives $A(\alpha-2k)+\beta-2l=0$.
Conversely, this equality implies $P\theta=2U(Ak+l)\in2\Z^2$.

Let $T_i=\conv(0,p_{2i-1},p_{2i})$ and $T=T_1+T_2$. Both triangles have
area $m/2$, since
\begin{equation}\label{equal}
 -\det(p_1,p_2)=\det(p_3,p_4)=b\det U,\qquad
 m=|b\det U|\in\Z_{>0}.
\end{equation}
We have $P\theta=(xp_1+yp_2)+(up_3+vp_4)$, and $(x,y)\mapsto xp_1+yp_2$
maps $\Delta$ affinely onto $T_1$, the normalized angles $1-x-y$, $x$,
$y$ becoming barycentric coordinates. The same holds for $T_2$. We use $V$
also for the induced functions on $T_1$ and $T_2$. For $t\in T$, the
slice $\{P\theta=t\}$ is thus identified with the set of decompositions
$t=t_1+t_2$ with $t_i\in T_i$. It contains a decomposition with both
$t_i$ interior if and only if $t\in\Int T$, since the relative interior
of a linear image of a convex set is the image of its relative interior.

Write $W_i=V/\pi$ on $T_i$. If a vertex $p$ of $T_1$ is paired
with $z\in\Int T_2$, denote the vectors from $p$ to the two other
vertices by $h_1,h_2$ and put
\[
 g_j=-d(W_2)_z(h_j)\qquad(j=1,2).
\]
These are the derivatives of $W_2$ when the first point moves along
the two edges and the sum stays fixed. We use the same convention
with the indices interchanged.

\begin{lem}[Boundary maxima]\label{boundary}
A pair $(p,z)$ as above maximizes $\VV(t_1,t_2)=V(t_1)+V(t_2)$ on the
slice $t_1+t_2=p+z$ if and only if
\begin{equation}\label{vertexcondition}
 e^{g_1}+e^{g_2}\le1 .
\end{equation}
In particular, $g_1$ and $g_2$ are then strictly negative.

Assume \eqref{V} and let $t\in\Int T\cap2\Z^2$. Then at every maximum of
$\VV$ on the slice over $t$, one component is a vertex of its triangle
and the other is an interior lattice point of its triangle, different
from the centroid. In particular, the maximum is strictly less than
$V_*$.
\end{lem}
\begin{proof}
Move the first point from $p$ in the direction
$\lambda_1h_1+\lambda_2h_2$, with $\lambda_1,\lambda_2\ge0$, and
compensate at $z$. At time $s$ its barycentric coordinates are
$1-(\lambda_1+\lambda_2)s,\lambda_1s,\lambda_2s$. Since
$\Lambda(t)=-t\log(2t)+t+O(t^3)$ and $\Lambda(\pi-t)=-\Lambda(t)$, the
right derivative of $W_1$ at $s=0$ is
\begin{equation}\label{entropy}
 H(\lambda_1,\lambda_2)=(\lambda_1+\lambda_2)\log(\lambda_1+\lambda_2)
 -\lambda_1\log\lambda_1-\lambda_2\log\lambda_2,
 \qquad 0\log 0=0 .
\end{equation}
This is the first variation at a doubly degenerate tetrahedron
\cite[Proposition~6.8]{Gue}, written for arbitrary nonnegative edge
speeds. Up to a positive factor, every nonzero feasible direction has
$\lambda_1=r$, $\lambda_2=1-r$ with $0\le r\le1$. With this
normalization the largest right derivative of $\VV/\pi$ is
\[
 \max_{0\le r\le1}\{H(r,1-r)+rg_1+(1-r)g_2\}
 =\log(e^{g_1}+e^{g_2}),
\]
attained at $r=e^{g_1}/(e^{g_1}+e^{g_2})$. As $\VV$ is concave on the
slice, $(p,z)$ is a maximum if and only if all these one-sided
derivatives are nonpositive, which is \eqref{vertexcondition}.
Compare Luo's entropy inequality \cite[Lemma~2.7]{Luo}.

Now let $t$ be as in the second assertion. The slice over $t$ is
compact and contains pairs of interior points, so the maximum of $\VV$
on it is positive. Suppose that it is attained at a pair of interior
points. Put $\mathbf X=(X,Y)\T$. Since $U$ is invertible, the tangent
vectors to the slice are $(\dot\alpha,\dot\beta)=(h,-Ah)$ with
$h\in\R^2$. By \eqref{gradient} and symmetry of $A$, stationarity gives
\[
 0=-\pi h\T\bigl(\log|1-\mathbf X|-A\log|\mathbf X|\bigr)
 \qquad(h\in\R^2).
\]
Thus $\log|1-\mathbf X|=A\log|\mathbf X|$ componentwise.
Choose $k,l$ as in \eqref{phase}. Then
$\ell=\log|\mathbf X|+\pi\ii(\alpha-2k)$ solves \eqref{eqn}, and both
coordinates of $\mathbf X=\exp\ell$ lie in $\HH$, contrary to
\eqref{V}.

So every maximum has a component on the boundary, and only one, since
otherwise $\VV=0$. If this component lies on an open edge, move it
towards the centroid and absorb the displacement in the interior
component. The barycentric coordinate that was zero contributes a
positive multiple of $-s\log s$ to the change of $\VV$, while all other
contributions are $O(s)$, as in \cite[Proposition~6.7]{Gue}. This
strictly increases the volume for small $s>0$. Therefore the
boundary component is a vertex, and the other component, which is $t$
minus this vertex, is an interior lattice point. It is not the
centroid, since there $g_1=g_2=0$, violating \eqref{vertexcondition}.
Consequently the maximum is the volume of a noncentral point, which is
less than $V_*$.
\end{proof}

\begin{cor}\label{listmax}
Assume \eqref{V} and let $t\in\Int T\cap2\Z^2$. Suppose that a
decomposition $t=t_1+t_2$ with $t_i\in T_i$ satisfies
$\VV(t_1,t_2)\ge V(z)$ for every decomposition $t=p+z$ of $t$ into a
vertex $p$ of one triangle and an interior lattice point $z$ of the
other. Then $(t_1,t_2)$ is a maximum of $\VV$ on the slice over $t$.
\end{cor}
\begin{proof}
By Lemma~\ref{boundary} the maximum is attained at one of the
decompositions $t=p+z$, where $\VV=V(z)$.
\end{proof}
Note that in every such decomposition $p$ and $z$ are congruent modulo
two, because $t$ is even.

\subsection{Volume estimates}
For $0<\lambda<1$ let $T_i(\lambda)$ be the image of $T_i$ under the
homothety of ratio $\lambda$ centred at its centroid. All barycentric
coordinates of its points are at least $(1-\lambda)/3$. In each triangle
let $\Delta_8$ be the region where all three barycentric coordinates are
at least $1/8$, and $E$ the region where all three lie in
$[1/12,17/24]$.
\begin{lem}\label{volume}
Let $t_i\in T_i$ for $i=1,2$. Then $V(t_1)+V(t_2)>V_*$ in each of the
following cases.
\begin{enumerate}
\item Each $t_i$ lies in $\Delta_8$ or in $E$.
\item $t_1\in T_1(4/5)$ and $t_2\in T_2(2/5)$.
\end{enumerate}
\end{lem}
\begin{proof}
Integrating the Fourier series of $-\log(2\sin t)$ gives
$\Lambda(t)=\frac12\sum_{n\ge1}\sin(2nt)/n^2$. With
$S(t)=\sum_{n\ge1}\sin(nt)/n^2$ we get
$V_*=3\Lambda(\pi/3)=\tfrac32 S(2\pi/3)$, and separating the even terms
shows that $S(\pi/3)=\tfrac32 S(2\pi/3)=V_*$. The
nonzero terms of this series come in pairs of equal sign, and after the
first fourteen terms each negative pair dominates the following positive
pair. Thus $V_*$ is less than $\sqrt3/2$ times
\[
 1+\tfrac14-\tfrac1{16}-\tfrac1{25}+\tfrac1{49}+\tfrac1{64}
 -\tfrac1{100}-\tfrac1{121}+\tfrac1{169}+\tfrac1{196}
 <1177/1000,
\]
and $\sqrt3<1733/1000$ gives $V_*<51/50$.

Since $V$ is concave, it suffices to check the assertions at the
vertices of the regions. The vertices of $T_i(\lambda)$ have barycentric
coordinates $(1-\lambda,1-\lambda,1+2\lambda)/3$ up to order, so
$\Delta_8=T_i(5/8)$, and the vertices of $E$ have coordinates
$(2,5,17)/24$ up to order. At the vertices of $T_i(\lambda)$ the volume
is $v(\pi(1-\lambda)/3)$, where $v(t)=2\Lambda(t)-\Lambda(2t)$. For
$0\le t\le\pi/5$ we have $v'(t)=2\log(2\cos t)$ and $\tan t\le6t/5$,
because $\tan t/t$ is increasing and $\tan^2(\pi/5)=5-2\sqrt5$.
Integrating twice gives $v(t)\ge2t\log2-2t^3/5$, and consequently
\[
 2v(\pi/8)\ge \tfrac{\pi}{2}\log2-\tfrac{\pi^3}{640}>\tfrac{51}{50},
 \qquad
 v(\pi/15)+v(\pi/5)\ge \tfrac{8\pi}{15}\log2-\tfrac{56\pi^3}{16875}
 >\tfrac{51}{50}.
\]
This proves (2), and (1) when both points lie in $\Delta_8$. At a vertex
of $E$, with $a_0=\pi/12$ and $b_0=5\pi/24$, the volume is
\[
 \int_0^{a_0}\log\frac{\sin(t+b_0)}{\sin t}\,dt
 \ge a_0\log(7/2)+b_0\log(7/5)
       -\frac{(a_0+b_0)^3-b_0^3}{15}>\frac{51}{100},
\]
where we used $\log(\sin t/t)\ge\log(1-t^2/6)\ge-t^2/5$ for
$0\le t\le1$. Since also $v(\pi/8)>51/100$, this proves the remaining
cases of (1). All the displayed strict inequalities follow from
$\pi>3.14$, $\pi^3<32$, $\log2>0.693$, $\log(7/2)>1.25$ and
$\log(7/5)>0.336$. For the logarithms, five terms of the series for
$2\operatorname{arctanh}((x-1)/(x+1))$ suffice.
\end{proof}

\section{A lattice width bound}\label{widths}
For a convex body $S\subset\R^2$ and an integral linear form $w$ write
$\width_w(S)=\max_S w-\min_S w$, and let $L$ be the lattice width of
$T$, that is, the minimum of $\width_w(T)$ over nonzero integral $w$.
Widths are additive under Minkowski sums. Thus, if
$wP=(a_1,b_1,a_2,b_2)$, then
\[
 \width_w(T)=\sum_{i=1}^2
 \bigl(\max(0,a_i,b_i)-\min(0,a_i,b_i)\bigr),
\]
and each summand is positive by \eqref{equal}. As $w$ runs through the
integral forms, $wP$ runs bijectively through $\LL$. Since
$P\Z^4=\Z^2$, the four edge vectors $p_1,\dots,p_4$ of $T_1$ and $T_2$
at the origin generate $\Z^2$.

\begin{thm}\label{widththm}
If $b\ne0$ and \eqref{V} holds, then $L\le3$.
\end{thm}

The bound is sharp. For $K_1$, which satisfies \eqref{V} by
Section~\ref{scalarsec}, the condition $K_1n\in\Z^2$ for $n\in\Z^2$
forces both entries of $n$ to be even. Width two would require
$|n_i|\le1$ for both $i$, hence $n=0$. Taking $n=(2,0)\T$ gives
$K_1n=(2,-1)\T$ and width three.

We assume \eqref{V} and $L\ge4$ and derive a contradiction.
The sharp planar flatness theorem of Hurkens \cite{Hur} bounds the
lattice width of a convex body with no interior lattice point by
$1+2/\sqrt3$. By Lemmas~\ref{boundary}
and~\ref{volume}, $T_1(5/8)+T_2(5/8)$ contains no point of $2\Z^2$,
since any such point lies in $\Int T$ and has a decomposition of volume
greater than $V_*$. Applying the flatness theorem to half of this set, which has
width $5L/16$, we get
\begin{equation}\label{flat}
 \frac{5L}{16}\le1+\frac2{\sqrt3},\qquad L\le6 .
\end{equation}
If $m\le3$, the only possible interior lattice point of a triangle is
its centroid, because barycentric coordinates of lattice points lie in
$m^{-1}\Z$. Lemma~\ref{boundary} then shows that $\Int T$ contains no
point of $2\Z^2$, and flatness applied to $T/2$ gives $L\le4$.

We first exclude $m\le3$ by examining the vertical sections of $T$ over
integral abscissae (Section~\ref{small}). Long vertical chords of the
contracted triangles then exclude $m\ge8$ (Sections~\ref{long}
and~\ref{large}). Only for $4\le m\le7$ do we have to control individual
boundary maxima (Sections~\ref{pairs} and~\ref{parallel}).

\subsection{Small triangles}\label{small}
Suppose that $m\le3$, so that $L=4$. Choose unimodular coordinates in
which a primitive form attaining the width is the horizontal coordinate,
and translate the two triangles separately by lattice vectors so that
both have leftmost abscissa zero. Then $T$ lies in the strip
$0\le x\le4$, the even lattice points become one prescribed coset of
$2\Z^2$, and the edge vectors of the two triangles still generate
$\Z^2$. Let $\ell_j$ be the length of the vertical section of $T$ at
$x=j$. It suffices to prove
\begin{equation}\label{chords}
 \ell_2>2,\qquad \max(\ell_1,\ell_3)>2 .
\end{equation}
Indeed, an open vertical segment of length greater than two contains
points of both vertical parities, so whatever the horizontal parity of
the prescribed coset, the interior of $T$ meets it.

\emph{Horizontal widths $1$ and $3$.}
After reflections and translations the vertices of $T_1$ are
$(0,0),(0,m),(1,k)$. If $m\ge2$, the sections of $T$ at $x=1,2$ contain
the sum of this vertical edge and a section of $T_2$ of positive length,
so $\ell_1,\ell_2>2$. Let $m=1$, and write the vertices of $T_2$ as
$(0,0),(h,f),(3,d)$. Since $|3f-hd|=1$, we have $h=1$ or $2$, and after
an integral shear we have $d=\pm1$ and $\min(0,d)\le f\le\max(0,d)$. Thus
$T_2$ has vertical width one, so $T_1$ has vertical width at least
three, that is, $k\ge3$ or $k\le-2$. For $j=1,2$ the section of $T$ at
$x=j$ contains the segment $dj/3+[0,1]$ and the point $k+d(j-1)/3$,
hence $\ell_j\ge3-1/3$.

\emph{Horizontal widths $2$ and $2$, with no vertical edge.}
Then the vertices of $T_i$ are
\[
 (0,0),\quad(1,b_i+\eps_i m/2),\quad(2,2b_i),\qquad \eps_i=\pm1,
\]
and since the middle vertex is integral, the $b_i$ are either both
integers or both halves of odd integers. Interchanging the triangles if
necessary, we may assume $k=b_2-b_1\ge0$. After the shear
$y\mapsto y-tx$, the vertical width of $T_i$ is
$\max(2|b_i-t|,|b_i-t|+m/2)$. If $m\le2$ and $k\le1$, let $t$ be an
integer nearest to $(b_1+b_2)/2$. For $m=1$ both distances $|b_i-t|$
are $1/2$, and for $m=2$ one is zero and the other at most one. Thus the
total vertical width is at most two or three, respectively, contradicting
$L=4$. So $k\ge2$ if $m\le2$. If $m=3$, then $k\ge1$, for otherwise
all edge vectors would satisfy $y\equiv(b_1+3/2)x\pmod3$ and could not
generate $\Z^2$.

The section $I_i$ of $T_i$ at $x=1$ has length $m/2$. The
section of $T$ at $x=2$ contains $2b_1$, $2b_2$ and $I_1+I_2$, so
$\ell_2\ge\max(2k,m)>2$. Moreover
\[
 \ell_1\ge\max I_2-\min I_1,\qquad
 \ell_3\ge 2k+\max I_1-\min I_2 ,
\]
and the sum of the right-hand sides is $2k+m>4$, as required.

\emph{Horizontal widths $2$ and $2$, with a vertical edge.}
A vertical edge of a triangle of horizontal width two has length $m/2$,
so here $m=2$. The two triangles cannot both have a vertical edge, since
then all edge vectors would have even abscissae. After reflections,
translations and a shear, their vertex sets are
\[
 \{(0,0),(1,\eps),(2,0)\},\qquad \{(0,0),(0,1),(2,d)\},
 \qquad \eps=\pm1.
\]
A vertical reflection followed by a translation replaces $d$ by $1-d$,
so we may take $d\ge1$. The total vertical width is then $1+d$, whence
$d\ge3$. The section at $x=2$ contains $0$ and $d$, so $\ell_2\ge3$,
while $\ell_1\ge(d+1)/2-\min(0,\eps)$ and
$\ell_3\ge d/2+\max(0,\eps)$. Adding gives $\ell_1+\ell_3\ge d+3/2>4$.
This proves \eqref{chords} and excludes $m\le3$.

\subsection{Long chords}\label{long}
Consider a triangle with vertex abscissae $x_0\le x_1\le x_2$ and
horizontal width $r=x_2-x_0$. Its longest vertical chord is at $x_1$
and has length $m/r$ by the area formula. On each of $[x_0,x_1]$ and
$[x_1,x_2]$ of positive length, the chord length varies linearly from
$m/r$ at $x_1$ to zero at the other endpoint. If two abscissae
coincide, the vertical edge itself is the longest chord and there is
only one such interval. After
contraction by $\lambda$ the horizontal width is $\lambda r$ and the
longest chord has length $\lambda m/r$. By linearity on either side of
the peak, the abscissae at which the contracted triangle has a vertical
chord of length at least two form a closed interval of length
$\lambda r(1-2r/(\lambda m))$, that is,
\begin{equation}\label{longchord}
 \lambda r-2r^2/m,
\end{equation}
provided this is nonnegative (length zero meaning a single point).
Suppose that this length plus the horizontal width of the other
contracted triangle is at least two. Then we can first choose an
abscissa in this interval and an abscissa of the other contracted
triangle with even sum, and then points on the corresponding vertical
sections whose sum is even. Equality in either length condition suffices, since the closed
contracted triangles lie in the interiors of the original ones. The same argument works for any
prescribed coset of $2\Z^2$, as needed after the translations of
Section~\ref{small}.

For $m\ge4$ each triangle has lattice width at least two. Otherwise one
of them has horizontal width $r=1$ in suitable coordinates, and the
other has horizontal width at least $L-1$. Taking both ratios equal to
$5/8$, the sum of the lengths just considered is at least
$5/8-2/m+5(L-1)/8=5L/8-2/m\ge2$, contradicting Lemmas~\ref{boundary}
and~\ref{volume}.

\subsection{Large triangles}\label{large}
Assume now that $m\ge8$, and let $r\le s$ be the horizontal widths of
the two triangles with respect to a form attaining the width $L=r+s$.
By Section~\ref{long}, $r\ge2$. If $r=2$ and $L\ge5$, then
$5L/8-8/m\ge2$, and \eqref{longchord} with $\lambda=5/8$ gives a
contradiction as before. By \eqref{flat} only $r=s=2$ and $r=s=3$
remain. Translate as in Section~\ref{small}, so that the vertex
abscissae of each triangle are $0,j,r$ for some $0\le j\le r$. At least
one triangle has $0<j<r$, since otherwise all edge vectors would have
abscissae divisible by $r$.

We now work in the regions $E$ of Lemma~\ref{volume}. Write $\rho=j/r$.
The point of the triangle at abscissa $r\tau$ whose barycentric
coordinate at the vertex with abscissa $j$ equals $t$ has coordinates
\begin{equation}\label{paramsec}
 1-\tau-(1-\rho)t,\qquad t,\qquad \tau-\rho t
\end{equation}
at the vertices with abscissae $0$, $j$ and $r$. If the values of $t$
for which all three lie in $[1/12,17/24]$ form an interval of length
$h$, the corresponding vertical segment has length $mh/r$ by the
determinant formula. We choose the same $\tau$ in both triangles, with
$2r\tau$ of the required horizontal parity. The two segments then have
total length $m(h_1+h_2)/r$, so a point of the required vertical parity
exists as soon as $h_1+h_2\ge r/4$.

Let $r=2$. For even horizontal parity, taking $\tau=1/2$ gives
$h\ge1/3$ in either triangle. For odd parity take $\tau=1/4$ or $3/4$,
on the side of the repeated abscissa if one triangle has a vertical
edge. For $\rho=1/2$ the allowed interval contains $[1/12,1/3]$. For a
triangle with a repeated abscissa, two of the coordinates in
\eqref{paramsec} vary with constant sum $3/4$, so again $h\ge1/4$. In
all cases $h_1+h_2\ge1/2=r/4$.

Let $r=3$. Imposing the bounds $1/12$ and $17/24$ on the three
expressions in \eqref{paramsec} gives the following lengths $h$.
Replacing $\rho$ by $1-\rho$ reverses each row.
\[
\begin{array}{c|ccc}
 \rho\backslash\tau &1/3&1/2&2/3\\ \hline
 0 &1/2&1/3&1/6\\
 1/3 &15/24&13/24&7/24
\end{array}
\]
For instance, for $\rho=1/3$ the conditions on $1-\tau-2t/3$, $t$ and
$\tau-t/3$ give intervals with left endpoint $1/12$ and right endpoints
$17/24$, $5/8$ and $3/8$ for $\tau=1/3,1/2,2/3$, respectively. At least
one triangle has $\rho=1/3$ or $2/3$. For odd horizontal parity we take
$\tau=1/2$, and the middle column gives $h_1+h_2\ge13/24+8/24=21/24$.
For even parity both $\tau=1/3$ and $\tau=2/3$ are available, and the
average of $h_1+h_2$ over these two choices is at least
$11/24+8/24=19/24$. In both cases the required bound $3/4$ is exceeded,
and this contradiction excludes $m\ge8$.

\subsection{Pairing lattice points modulo two}\label{pairs}
There remain the cases $4\le m\le7$. Every interior lattice point has
barycentric coordinates at least $1/m>1/8$. If two such points, one
from each triangle, were congruent modulo two, their sum would be
an even point forbidden by Lemmas~\ref{boundary} and~\ref{volume}. We
call two points of the same class modulo two a \emph{match}. Classes are
always taken in the original lattice, even when a single triangle is
described in its own affine coordinates.

Each triangle has lattice width at most $\sqrt{4m/3}$. To see this,
evaluate integral linear forms on the two edge vectors at a vertex.
The image is a lattice of covolume $m$ in $\R^2$. A form has width at most
$r$ on the triangle exactly when its image lies in the hexagon
$\max(|x|,|y|,|x-y|)\le r$, which has area $3r^2$, so Minkowski's convex
body theorem gives a nonzero form whenever $3r^2>4m$. Letting $r$
decrease to $\sqrt{4m/3}$ gives the bound.

\subsubsection*{Even $m$}
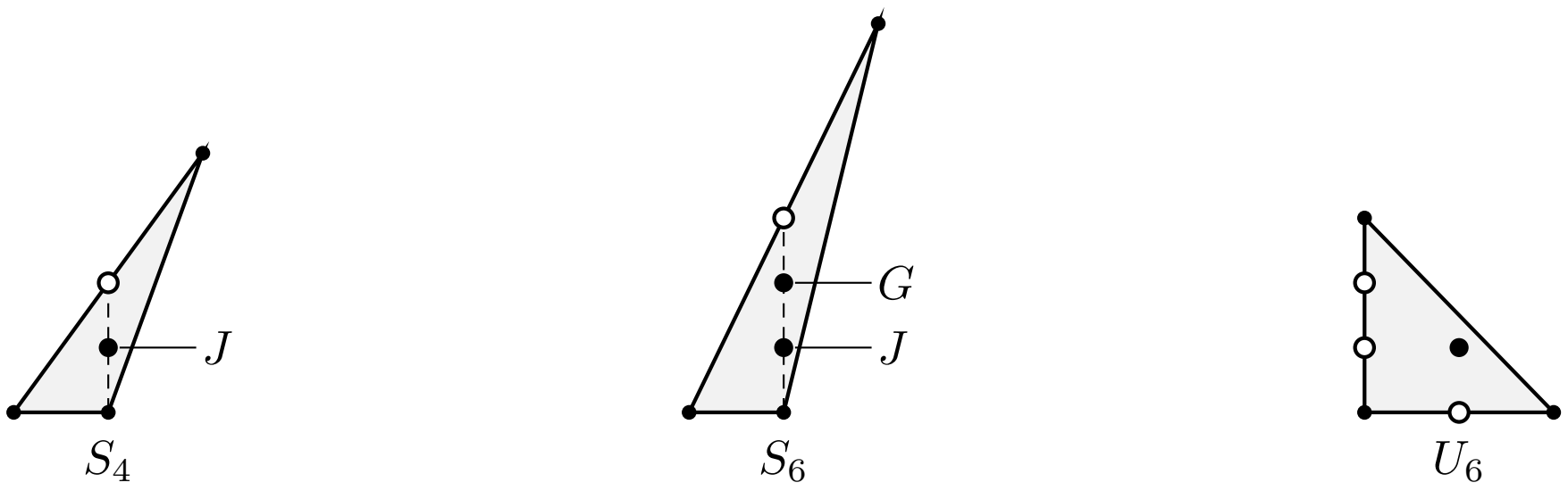
\begin{figure}[ht]
\centering
\begin{tikzpicture}[x=7mm,y=4.8mm,thick,font=\small]
\foreach \shiftx/\mh in {0/4,5/6}{
\begin{scope}[xshift=\shiftx cm]
\draw[fill=black!5] (0,0)--(1,0)--(2,\mh)--cycle;
\draw[densely dashed,thin] (1,0)--(1,\mh/2);
\foreach \pt in {(0,0),(1,0),(2,\mh)}\fill \pt circle (1.55pt);
\draw[fill=white] (1,\mh/2) circle (2pt);
\fill (1,1) circle (2pt);
\draw[thin] (1.12,1)--(1.93,1) node[right,inner sep=1pt] {$J$};
\ifnum\mh=6 \fill (1,2) circle (2pt);
\draw[thin] (1.12,2)--(1.93,2) node[right,inner sep=1pt] {$G$};\fi
\node at (1,-.75) {$S_{\mh}$};
\end{scope}}
\begin{scope}[xshift=10cm]
\draw[fill=black!5] (0,0)--(0,3)--(2,0)--cycle;
\foreach \pt in {(0,0),(0,3),(2,0)}\fill \pt circle (1.55pt);
\foreach \pt in {(0,1),(0,2),(1,0)}\draw[fill=white] \pt circle (2pt);
\fill (1,1) circle (2pt);
\node at (1,-.75) {$U_6$};
\end{scope}
\end{tikzpicture}
\caption{The models for even $m$, each in its own lattice coordinates.
Open circles mark boundary lattice points other than vertices. Only
$S_6$ has an integral centroid $G$.}\label{models}
\end{figure}

For $m=4,6$ each triangle has lattice width exactly two, by the bound
just proved and Section~\ref{long}. Take coordinates in which it has
horizontal width two. If its vertices have three distinct abscissae, a
translation, a shear and a reflection bring it to
\[
 S_m=\conv\big((0,0),(1,0),(2,m)\big).
\]
Otherwise its vertices may be taken to be $(0,0),(0,m/2),(2,d)$, where
$d$ can be changed by even integers using shears. For $m=6$ the
reflection in the line $y=3/2$ replaces $d$ by $3-d$, so we may take $d$
even and then $d=0$. We call this triangle $U_6$. For $m=4$, an even
$d$ would put both edge vectors in $2\Z^2$. The edge vectors of the
other triangle are dependent modulo two since its determinant is even.
The four edge vectors would then span at most a line modulo two and
could not generate $\Z^2$. For odd $d$ a shear gives
$d=1$, and $(x,y)\mapsto(y,2y-x)$ maps the triangle onto $S_4$. The
models are shown in Figure~\ref{models}.

In the original coordinates the classes modulo two of the vertices of
$T_i$ form a line $\{0,a_i\}$ in $\mathbb F_2^2$, and $a_1\ne a_2$.
Indeed, the two edge vectors of each triangle are dependent modulo two because its
determinant is even, while all four edge vectors span $\mathbb F_2^2$.
In $S_m$ the interior lattice points are $(1,j)$, $1\le j<m/2$, with
barycentric coordinates $(j,j,m-2j)/m$ up to order. The point
$J=(1,1)$ is not congruent to a vertex of $S_m$, while in $S_6$ the
other interior point $G=(1,2)$ is the centroid and is congruent to the
vertex $(1,0)$. In $U_6$ the unique interior lattice point $(1,1)$ has
barycentric coordinates $(1,2,3)/6$ up to order and is not congruent to
a vertex. These statements do not depend on the choice of coordinates,
since our coordinate changes are affine and unimodular.

We shall use the following observation. Let $z$ be an interior lattice
point of one triangle and $e$ a lattice point on an open edge of the
other, and suppose that $z$ and $e$ match. Then $z+e$ is an even point
of $\Int T$, and moving $e$ slightly into its triangle, with the sum
fixed, strictly increases $\VV$ beyond its value $V(z)$ at $(z,e)$. By
Lemma~\ref{boundary}, this is impossible if $V(z)$ is at least the
volume of every interior lattice point that can occur in a boundary
maximum on this slice.

\begin{itemize}
\item Two copies of $U_6$. The interior point of $T_i$ is congruent to
$a_j$ $(j\ne i)$ or to $a_1+a_2$, and the two interior points do not
match. If neither were congruent to a vertex of the other triangle, both
would be congruent to $a_1+a_2$. So one of them is congruent to a vertex
of the other triangle. Both vertex classes of $U_6$ are represented by
lattice points on the open vertical side, so this interior point matches
an open-edge point. As the two interior points have the same volume, the
observation gives a contradiction.
\item If one triangle is $S_6$, its centroid does not match any vertex
of the other triangle, since the corresponding pair would have value
$V_*$, contrary to Lemma~\ref{boundary}. Hence the class of the centroid
is the nonzero element $a_i$ of its own line. For two copies of $S_6$,
each point $J$ must avoid the class of the other centroid, so both
points $J$ are congruent to $a_1+a_2$ and match each other. This is
impossible.
\item $S_6$ and $U_6$. The interior point of $U_6$ does not match the
centroid of $S_6$, so it is congruent to $a_1+a_2$, hence to no vertex
of $S_6$. It therefore cannot occur in a boundary maximum. The point $J$
of $S_6$ does not match the interior point of $U_6$, so it lies in the
nonzero vertex class of $U_6$. Matching $J$ with a point of this class
on the open vertical side of $U_6$, we find that the only possible
boundary maximum on the slice has volume $V(J)$, again a contradiction.
\item Two copies of $S_4$. As for $U_6$, at least one point $J$ matches
a vertex class of the other triangle. In $S_4$ the endpoints of the long
side from $(0,0)$ to $(2,4)$ are congruent, and its midpoint is
congruent to the opposite vertex. If $J$ lies in the latter class, it
matches an open-edge point, which is impossible as before. Otherwise
pair $J$ in turn with the two endpoints of the long side. In both
resulting slices $V(J)$ bounds every possible boundary maximum, so both
pairs are maxima by Corollary~\ref{listmax}. However, moving the two
endpoints along the long side towards each other gives opposite
derivatives at $J$, while Lemma~\ref{boundary} requires both to be
negative. This is impossible.
\end{itemize}

\subsubsection*{Odd $m$}
For $m=5,7$ every side is primitive. Its lattice length divides the
prime $m$, and length $m$ would give width one in the normal direction.
By Pick's formula each triangle has $(m-1)/2$ interior lattice points.
We show that each triangle has width two in some direction. For $m=5$
this follows from the bound $\sqrt{4m/3}$. For $m=7$, the three interior
points of a triangle are not all congruent modulo two, since otherwise
the midpoint of a closest pair among them would be an interior lattice
point closer to each of them than they are to each other. As the classes
of interior points of the two triangles are disjoint, each triangle has
interior points in exactly two classes, and the midpoint of its two
congruent interior points is the third one. Their common line has a
primitive lattice direction, so a unimodular change of coordinates
makes it vertical. Let $a$ be the horizontal width. The vertical
chord through the three points has length greater
than two, so $7/a>2$. If $a=3$, the vertex abscissae are $0,1,3$ or
$0,2,3$ up to translation, since a repeated abscissa would force
$3\mid7$. The vertical sections at the two interior integral abscissae
then have lengths $7/3$ and $7/6$, and the longer one ends at a vertex,
so neither contains three interior lattice points. Thus $a=2$.

Let $w_i$ be a primitive form of width two on $T_i$. No side of $T_i$
lies on a level line of $w_i$, since the sides are primitive and $m>2$,
so the values of $w_i$ at the vertices are three consecutive integers.
The interior lattice points lie on the level line of the middle value
and are consecutive lattice points there, so they occupy both classes of
the corresponding affine line in $\mathbb F_2^2$. These two affine lines,
for $i=1,2$, are disjoint, hence parallel, so $w_1\equiv w_2\pmod2$.
Suppose that the forms are not parallel, and write
$s=\width_{w_1}(T_2)$. In the coordinates $(w_1,w_2)$ the image of $T_2$
lies in a rectangle with sides $s$ and $2$, and its area is at most half
the area of this rectangle, as one sees by moving each vertex in turn to
a corner without decreasing the area. Since $\det(w_1,w_2)$ is even and
nonzero,
\[
 2m\le m|\det(w_1,w_2)|\le 2s.
\]
Now complete $w_1$ to unimodular coordinates and contract $T_1$ and
$T_2$ with ratios $4/5$ and $2/5$, using $w_1$ as horizontal form. By
\eqref{longchord}, $T_1(4/5)$ has vertical chords of length at least
two, as $8/5-8/m\ge0$, and $T_2(2/5)$ has horizontal width $2s/5\ge2$.
By Section~\ref{long} this gives an even point forbidden by
Lemmas~\ref{boundary} and~\ref{volume}. Therefore $w_1=\pm w_2$.

\subsection{Two parallel middle sections}\label{parallel}
Let $w$ be the common primitive form of width two, where $m=5$ or $7$.
By the argument above, the middle values of $w$ on the two triangles
have opposite parity. Both triangles have a vertex at the origin, where
$w$ vanishes, so $0$ is the middle value on exactly one of them.
Interchanging the triangles, together with the two coordinates of $A$,
we may assume that this is $T_1$. In the original coordinates we then
have
\begin{equation}\label{middle}
 w(p_1)=-w(p_2)=\pm1,\qquad w(p_3)w(p_4)=2 .
\end{equation}

In either triangle let $C$ be the vertex at which $w$ takes the middle
value, and $R,L$ the other two vertices. In unimodular coordinates with
first coordinate $w$, the area formula gives $R+L-2C=(0,\pm m)$, so
all interior lattice points lie on the segment from $C$ to $(R+L)/2$,
with barycentric coordinates
\[
 (j,j,m-2j)/m,\qquad 1\le j\le(m-1)/2
\]
with respect to $R,L,C$. Among these points the volume is largest for
$j=2$. Indeed, $(2,2,m-4)$ is the convex combination of $(m-2,1,1)$,
$(1,m-2,1)$ and $(1,1,m-2)$ with weights $1/(m-3)$, $1/(m-3)$ and
$1-2/(m-3)$, and for $m=7$ it is also the midpoint of $(1,3,3)$ and
$(3,1,3)$. The claim follows by symmetry and concavity of $V$.

In $T_1$ we have $C=0$ and $\{R,L\}=\{p_1,p_2\}$, so the point with
$j=2$ is $z=2(p_1+p_2)/m$. It lies in $2\Z^2$, as $(p_1+p_2)/m$ is the
lattice point with $j=1$. The pair $(z,0)$, with $0$ the vertex of
$T_2$, lies over the even point $z\in\Int T$, and its value $V(z)$ is at
least the volume of every interior lattice point of either triangle. By
Corollary~\ref{listmax} it maximizes $\VV$ on this slice. Since $z$ has
equal barycentric coordinates at $p_1$ and $p_2$, symmetry gives
\[
 d(W_1)_z(p_1)=d(W_1)_z(p_2)=h
\]
for some $h\in\R$. Write $p_3=\alpha p_1+\beta p_2$ and
$p_4=\gamma p_1+\delta p_2$. By \eqref{equal} and \eqref{middle},
\[
 \alpha\delta-\beta\gamma=-1,\qquad
 (\alpha-\beta)(\gamma-\delta)=2.
\]
When the vertex $0$ of $T_2$ moves along its edges $p_3$ and $p_4$, the
corresponding derivatives at $z$ are $g_1=-h(\alpha+\beta)$ and
$g_2=-h(\gamma+\delta)$, so
\[
 \begin{aligned}
 g_1g_2
 &=h^2(\alpha+\beta)(\gamma+\delta)\\
 &=h^2\bigl((\alpha-\beta)(\gamma-\delta)
               +2(\alpha\delta+\beta\gamma)\bigr)
 =4h^2\beta\gamma .
 \end{aligned}
\]
On the other hand, $(p_1,p_3)=UA$, $(p_2,p_4)=U$, and $A$ is positive
definite, so
\[
 -m^2\beta\gamma
 =\det(p_1,p_3)\det(p_2,p_4)=(\det U)^2\det A>0 .
\]
Hence $g_1g_2\le0$, whereas Lemma~\ref{boundary} requires both
derivatives to be strictly negative. This contradiction completes the
proof of Theorem~\ref{widththm}.\qed

In fact, the only use of \eqref{V} in the width argument was to exclude
an interior maximum over an even point in Lemma~\ref{boundary}. Thus
$L\ge4$ forces a solution of \eqref{eqn} in $\HH^2$.

\section{From small width to a linear equation}\label{shortsec}
We begin with the equation in rank one.

\begin{lem}\label{rankone}
Let $s>0$ be rational. If $e^w$ is real for every solution of
$1-e^w=e^{sw}$, then $s\in\{1/2,1,2\}$.
\end{lem}
\begin{proof}
Write $s=p/d$ in lowest terms. Every root $t$ of $t^p+t^d=1$ is nonzero
and gives a solution $w=d\log t$ with $e^w=t^d$. If $t^d$ is real, so is
$t^p=1-t^d$, and hence so is $t$, as $p$ and $d$ are coprime. Thus all
roots of $t^p+t^d-1$ are real. Replacing $s$ by $1/s$ if necessary, we
may assume $p>d$ unless $p=d=1$. There is exactly one positive root, and
it is simple. If $p$ is odd, there is no negative root, since
$(-r)^p+(-r)^d\le-r^p+r^d<1$ for $r>0$. If $p$ is even, then $d$ is odd,
and $r^p-r^d=1$ has exactly one positive solution, which is simple and
greater than one. So the polynomial has at most two roots, all simple,
and its degree $p$ is at most two.
\end{proof}

\begin{prop}\label{unit}
Assume $b\ne0$ and \eqref{V}. Then $A\one=\one$ or one of $A,A^{-1}$
has a diagonal entry equal to one.
\end{prop}
\begin{proof}
For $w=(a_1,b_1,a_2,b_2)\in\LL$ we call
$\sum_i\bigl(\max(0,a_i,b_i)-\min(0,a_i,b_i)\bigr)$ the width of $w$.
This is the width of $T$ in the corresponding direction. Choose a nonzero
$w\in\LL$ of minimal width. By Theorem~\ref{widththm} this width is two
or three, and by minimality $w$ is primitive in $\LL$. We may change the
sign of $w$, interchange the two pairs $(a_1,b_1)$ and $(a_2,b_2)$ by
interchanging the coordinates, and interchange the two entries within
\emph{both} pairs by passing to $A^{-1}$. Each pair has positive width,
and
\begin{equation}\label{pd}
 a_1b_1+a_2b_2=(b_1,b_2)A(b_1,b_2)\T>0.
\end{equation}

\subsubsection*{Width two}
Both pairs have width one, and a pair of width one is $(1,1)$, $(1,0)$,
$(0,1)$ or the negative of one of these. By \eqref{pd} one pair is
$\pm(1,1)$, and we may assume that the first pair is $(1,1)$. If the
second pair has a zero entry, we can arrange $w=(1,1,\pm1,0)$, which
means that the first column of $A$ is $(1,\pm1)\T$, so that $a=1$. If
the second pair is $(1,1)$, then $A\one=\one$. If it is $(-1,-1)$, then
$A=M(1+b,b,1+b)$. In this case solutions with $\ell_1=\ell_2$
correspond to solutions of the equation of Lemma~\ref{rankone} with
$s=1+2b$, so \eqref{V} and Lemma~\ref{rankone} give
$1+2b\in\{1/2,1,2\}$. Since $b\ne0$, this leaves $b=-1/4$ and $b=1/2$.
For both, $\ell=(\pi\ii/3,7\pi\ii/3)\T$ gives
$\exp(A\ell)_j=e^{-\pi\ii/3}=1-e^{\pi\ii/3}$ for $j=1,2$, a solution
with $X=Y=e^{\pi\ii/3}$, contradicting \eqref{V}.

\subsubsection*{Width three}
Now one pair has width two and the other width one. We may assume that
the first pair has width two. Up to the operations above, it is
$(2,0)$, $(2,1)$, $(2,2)$ or $(1,-1)$, and $(1,-1)$ is excluded by
\eqref{pd}. If the first pair is $(2,0)$, then by \eqref{pd} the second
is $(\eps,\eps)$ with $\eps=\pm1$, and $A(0,\eps)\T=(2,\eps)\T$ gives
$c=1$. If the first pair is $(2,2)$ and the second has a zero entry, we
may assume, after passing to $A^{-1}$ if necessary, that the second pair
is $(\eps,0)$. Then $A(2,0)\T=(2,\eps)\T$ gives $a=1$.

In the remaining cases $w=(2,d,p,q)$ with $d\in\{1,2\}$ and
$(p,q)=(\eps,\eps)$, $(\eps,0)$ or $(0,\eps)$, the last two only for
$d=1$. (In the rest of this proof $q$ denotes this integer.) Let $t$ be
$u+v$, $u$ or $v$ in these three cases, so that $w\theta=2x+dy+\eps t$,
and fix the even horizontal phase
\begin{equation}\label{horizontal}
 2x+dy+\eps t=1+\eps .
\end{equation}
For $0<t<1$ the value $2x+dy=1+\eps(1-t)$ is not an integer, so neither
point is a vertex of its triangle, while for $t=0$ both points lie on
the boundary. Thus, once we fix the second phase as well, any boundary
maximum on a slice containing a pair of interior points must occur at
$t=1$, with the second point at a vertex and the first in the interior.
Here we used the exclusion of open edges in Lemma~\ref{boundary}.

Complete $w$ to a basis $w,z_0$ of $\LL$, where $z_0=(E,B,G,H)$.
Projection to the second and fourth entries is injective on the
rational span of $\LL$, so $dH-qB\ne0$. Choose the sign of $z_0$ to
make this determinant positive. As vertical coordinate we use
\[
 z=z_0-\frac Bd w=(F,0,C,D).
\]
On the slice \eqref{horizontal} the condition $z_0\theta\in2\Z$ becomes
\begin{equation}\label{phasetarget}
 z\theta\in 2\Z-\frac{B(1+\eps)}d .
\end{equation}
Lemma~\ref{boundary} is applied with respect to the integral basis
$w,z_0$. On the fixed horizontal level the shear replaces the second
phase by a translate and preserves all variations within each slice.

Since $z$ lies in $\LL\otimes\Q$, we have $(F,C)\T=A(0,D)\T$, that is,
$F=bD$ and $C=cD$. Here $D=H-qB/d>0$, and $F=E-2B/d$ is a nonzero
integer for $d=1,2$. Comparing the two determinants in \eqref{equal}
for the basis $w,z$ and using $\det A>0$, we obtain
\begin{equation}\label{rowdata}
 dF=pD-qC,\qquad C,D>0,\qquad 2C-pF=dD\det A>0.
\end{equation}
 If $d=1$, then $z$ is integral, the right side
of \eqref{phasetarget} is $2\Z$, and $\gcd(C,D)=1$, since a common
divisor of $C$ and $D$ divides $F$ by \eqref{rowdata}, whereas $z$ is
primitive in $\Z^4$ since it belongs to the basis $w,z$ of the
saturated lattice $\LL$. If $d=2$, then $C,D\in\tfrac12\Z$ and the right
side of \eqref{phasetarget} is one residue class of integers modulo two.

On the slice \eqref{horizontal} we call $z\theta=Fx+Cu+Dv$ the height.
Let $I_0$ and $I_1$ be the closed intervals of heights at $t=0$ and
$t=1$. Every height strictly inside the convex hull of $I_0\cup I_1$ is
attained with all angles positive. Indeed, at $t=1/2$ both triangles
admit interior points satisfying \eqref{horizontal}, since
$0<1+\eps/2<2$. Join one such pair to a pair at each extreme height
of $I_0\cup I_1$. The two segments, with their extreme endpoints
omitted, consist of interior pairs and cover the required heights.
It therefore suffices to find a height in this open
hull which satisfies \eqref{phasetarget} and at which no boundary
maximum is possible.

\subsubsection*{The case $p=q=\eps$}
Here $t=u+v$. At $t=1$ the second point is one of the vertices
$(u,v)=(1,0)$, $(0,1)$, and the first satisfies $2x+dy=1$ with
$0<x<1/2$. Thus every boundary maximum has height in one of the open
intervals with endpoints $C,C+F/2$ and $D,D+F/2$, respectively. The
interval $I_1$ is the closed convex hull of these two intervals. Since
$|D-C|=d|F|$ by \eqref{rowdata}, the closed gap between them has length
$(d-1/2)|F|$ and lies strictly inside $I_1$. Any height in this gap that
satisfies \eqref{phasetarget} will do, including its endpoints, since a
vertex paired with a boundary point is never a maximum. For $d=2$ the
gap has endpoints in $\tfrac12\Z$ and length at least $3/2$, so it
contains two consecutive integers, one of which has the required parity.
For $d=1$ and $|F|\ge2$ the gap has length at least one and an integral
endpoint, so it contains an even integer.

It remains to treat $d=1$ and $|F|=1$. Put $a_0=\min(C,D)$. Then
$\max(C,D)=a_0+1$ and $I_0=\{F(1+\eps)/2\}$. Let $F=1$. For odd $a_0$
the gap $[a_0+1/2,a_0+1]$ contains the even integer $a_0+1$. For even
$a_0$ the height $2$ exceeds the value in $I_0$ and is at most
the left endpoint $a_0$ of $I_1$. Let $F=-1$. For even $a_0$ the gap
$[a_0,a_0+1/2]$ contains $a_0$, and for odd $a_0\ge3$ the height $2$
again lies to the left of $I_1$. For $a_0=1$ and $\eps=1$ take $0$, which
lies between $I_0=\{-1\}$ and $I_1=[1/2,2]$. Finally, for $a_0=1$ and
$\eps=-1$ we have $w+z=(1,1,0,1)$, of width two, contradicting the
choice of $w$.

\subsubsection*{The case $pq=0$}
Here $d=1$, and at $t=1$ the second point is a fixed vertex of its
triangle. At a boundary maximum the first point therefore satisfies
$2x+y=1$, that is, $y=y_0$ and $x=1-x-y=(1-y_0)/2$ for some $y_0$. Put
$\sigma=1-t$, and write the two barycentric coordinates of the second
point that vanish at the vertex as $r\sigma$ and $(1-r)\sigma$. Keeping
both phases fixed gives $y=y_0+\lambda(r)\sigma$ with $\lambda$ affine
in $r$. At the first point $\partial W_1/\partial x=0$, because its
coordinates $x$ and $1-x-y$ are equal, and by \eqref{gradient} the
other partial derivative involves the ratio
$\sin(\pi y_0)/\sin(\pi(1-y_0)/2)=2\sin(\pi y_0/2)$. The two edge
derivatives of Lemma~\ref{boundary} are therefore
\begin{equation}\label{endentropy}
 -\lambda(r)\log\bigl(2\sin(\pi y_0/2)\bigr),\qquad r=0,1 .
\end{equation}
Both must be strictly negative. So $\lambda$ has no zero on $[0,1]$,
and if $\lambda<0$, then $y_0<1/3$.

Let $(p,q)=(\eps,0)$, so that $t=u$, and take $v=r\sigma$. By
\eqref{rowdata}, $F=\eps D$ and $2C>D$. Keeping the height
$Fx+C(1-\sigma)+Dr\sigma$ fixed gives $dx/d\sigma=\eps(C/D-r)$, and
\eqref{horizontal} then gives
\[
 \lambda(r)=\eps(1-2C/D+2r),\qquad
 \begin{array}{c|cc}
 \eps&I_0&I_1\\ \hline
 +1 &[D,2D]&[C,C+D/2]\\
 -1 &[0,D]&[C-D/2,C].
 \end{array}
\]
If $C\le3D/2$, then $\lambda$ vanishes somewhere on $[0,1]$, so
\eqref{endentropy} rules out every boundary maximum. If $C>3D/2$
and $\eps=1$, a boundary maximum requires $y_0<1/3$, hence height
$C+D(1-y_0)/2>11D/6$. If $C>3D/2$ and $\eps=-1$, then $I_1$ lies
entirely above $D$.

For $D\ge3$ choose the least even integer strictly inside $I_0$.
Such an integer exists since $I_0$ has length $D$. For $\eps=1$ it is
at most $D+2<11D/6$, and for $\eps=-1$ it is $2<D$. The preceding
alternatives therefore exclude a boundary maximum at the chosen height.

It remains to consider $D=1,2$, where the endpoints of $I_0$ matter.
\begin{itemize}
\item Let $D=1$. If $C=1$, then $z$ has width two. If $\eps=1$ and
$C\ge2$, or $\eps=-1$ and $C\ge3$, the height $2$ lies inside the hull
and is at most the left endpoint of $I_1$. If $\eps=-1$ and $C=2$, then
$w+z=(1,1,1,1)$, again of width two.
\item Let $D=2$. Then $C$ is odd and at least three. For $\eps=-1$ the
height $2$ works, and for $\eps=1$ and $C\ge5$ the height $4$ does. In the
remaining case $\eps=1$, $C=3$, the elements $w$ and $z$ give
$A=M(2,1,3/2)$, and $(A^{-1})_{22}=1$.
\end{itemize}

Let $(p,q)=(0,\eps)$, so that $t=v$, and take $u=r\sigma$. Now
$F=-\eps C$, and keeping the height $Fx+Cr\sigma+D(1-\sigma)$ fixed
gives $dx/d\sigma=\eps(r-D/C)$. Thus
\[
 \lambda(r)=\eps(1+2D/C-2r),\qquad
 \begin{array}{c|cc}
 \eps&I_0&I_1\\ \hline
 +1 &[-C,0]&[D-C/2,D]\\
 -1 &[0,C]&[D,D+C/2].
 \end{array}
\]
If $D\le C/2$, then $\lambda$ vanishes on $[0,1]$ and there is no
boundary maximum. For $\eps=1$ the height $0$ always works, since $I_1$
lies strictly above $0$ when $D>C/2$. Let $\eps=-1$. If $D>C/2$, a
boundary maximum requires $y_0<1/3$, hence a height
$D+C(1-y_0)/2>5C/6$. Thus for $C\ge3$ the height $2$ works in either
range of $D$. If $C\le2$
and $D\ge2$, the height $2$ works as well, being at most the left
endpoint of $I_1$. This leaves $D=1$ and $C\le2$. For $C=1$ the element
$z$ has width two, and for $C=2$ we get $A=M(4,2,2)$, with
$(A^{-1})_{22}=1$.
\end{proof}

\section{Proof of the classification}\label{scalarsec}
\subsection{The off-diagonal entry}

\begin{lem}\label{coupling}
Let $A=M(1,b,c)$, $c>b^2$, $b\ne0$, and suppose that \eqref{V}
holds. Then $b=1$, $b=-1/2$ or $(b,c)=(-1,2)$.
\end{lem}
\begin{proof}
Write $b=\eps p/q$ with coprime positive integers $p,q$ and $\eps=\pm1$,
and let $h$ be the denominator of $q^2c$. Put
\[
 s=x+y,\qquad j=qs+\eps pu,\qquad z=\eps(p/q)x+cu+v,
\]
and choose an integer $k$ with $q^2hc+\eps pk\equiv0\pmod q$. Then the
phase conditions \eqref{phase} become
\begin{equation}\label{twophases}
 j\in2\Z,\qquad qhz+(k/q)j\in2\Z .
\end{equation}
Indeed, an element $(v_1,u_1,v_2,u_2)$ of $\LL$ pairs with $\theta$ to
$r(s+\eps pu/q)+tz$, where $r=u_1$ and $t=u_2$ are integers. Integrality
of the coefficients of $x$ and $u$ requires $q\mid t$ and
$\eps pr+qct\in q\Z$, respectively. Writing $t=qt'$ gives
$q^2ct'\in\Z$, or $h\mid t'$. On putting $t'=hn$, the remaining
congruence becomes $r\equiv kn\pmod q$. Conversely these conditions
make every coefficient integral. Thus $j$ and $qhz+(k/q)j$ form a
basis of these linear forms.

Restrict both points to $\Delta_8$ and fix $s\in[1/4,7/8]$ and
$u\in[1/8,3/4]$. Varying $x$ and $v$ independently, the second phase in
\eqref{twophases} sweeps an interval of length $h\ell$, where
\[
 \ell=p(s-1/4)+q(3/4-u).
\]
If $j$ is even and $h\ell\ge2$, this interval meets $2\Z$, contradicting
Lemmas~\ref{boundary} and~\ref{volume}. If $q\ge4$, fix $u=1/8$ and vary
$s$. If $p\ge4$, fix $s=3/4$ and vary $u$. In either case $j$ runs
through an interval of length at least $5/2$, so it takes an even value,
and $\ell\ge2$. If $p=3$ or $q=3$, the following choices give $j$ even
and $\ell\ge2$.
\[
\begin{array}{c|cc}
 &s&u\\ \hline
 q=3,\ p\le2 &(2-\eps p/8)/3 &1/8\\
 p=3,\ q\le2,\ \eps=-1 &7/8 &7q/24\\
 p=3,\ q=1,\ \eps=1 &7/8 &3/8\\
 p=3,\ q=2,\ \eps=1 &13/16 &1/8
\end{array}
\]
Hence $p,q\le2$. For $b=1/2,2,-2$ take $s=7/8$ and $u=1/4,9/16,7/16$,
respectively. Then $j$ is even and $\ell>1$, which forces $h=1$.

Let $b=1/2$. Then $4c\in\Z$. Take $j=2$, so that $s=1-u/2$, and the
second condition in \eqref{twophases} reads $z\in\Z-k/2$. For $0<u<1$
the values of $z$ with all angles positive form the interval
\[
 cu<z<cu+s/2+1-u.
\]
For small $u>0$ it contains $1/2$ and $1$, hence a value of the
prescribed residue. A boundary maximum, with one point at a vertex and
the other interior, can occur only at $u=1$, where $c<z<c+1/4$. This
interval contains no point of $\tfrac12\Z$, since $c\in\tfrac14\Z$. This
contradicts Lemma~\ref{boundary}.

Let $b=\pm2$. Then $c$ is an integer with $c>4$, and since $q=h=1$ and
$j$ will be even, the second condition in \eqref{twophases} says that
$z$ is even. Take $j=2$ for $b=2$ and $j=0$ for $b=-2$. The values of
$z$ with all angles positive are, respectively,
\[
 \begin{array}{lll}
 s=2-2u,&1/2<u<1,&cu<z<5+(c-5)u,\\
 s=2u,&0<u<1/2,&(c-4)u<z<1+(c-1)u .
 \end{array}
\]
Their unions over $u$ are $(c/2,c)$ and $(0,(c+1)/2)$, and each contains
an even integer. A vertex paired with an interior point can occur only
at $u=1/2$, with $x=0$ or $1$, and then $z=c/2+bx+v$ with $0<v<1/2$ is
not an integer. Again Lemma~\ref{boundary} is contradicted.

Finally let $b=-1$ and take $j=0$, so that $s=u$ and the second
condition reads $hz\in2\Z$. For $0<u<1$ the values with all angles
positive are $(c-1)u<z<(c-1)u+1$, with union $(0,c)$. A vertex requires
$u=0$ or $1$, and then both points lie on the boundary, so no boundary
maximum is possible. So $z=2/h$, which satisfies the phase
conditions, must lie outside $(0,c)$, that is, $c\le2/h$. Since $c>1$
and $hc\in\Z$, this forces $h=1$ and $c=2$. The remaining values $b=1$ and $b=-1/2$ are
those in the statement.
\end{proof}

\subsection{A reciprocal cubic}
For $d>0$ consider $K_d$, and for a solution put $t=\exp(\ell_2/2)$.
The first equation gives $X=t/(1+t)$, and $Y=t^2$. Squaring the second
equation gives $(1-t^2)^2=(1+t)\exp(d\ell_2/2)$, and cancelling $1+t$ we
obtain
\begin{equation}\label{cubic}
 P(t)=(1-t^2)(1-t)=\exp(d\ell_2/2).
\end{equation}
Conversely, write $d=u/v$ in lowest terms. Every root $t$ of
$f(t)=P(t)^v-t^u$ comes from a solution. Indeed, $t\ne0,\pm1$, and as
$w$ runs through the logarithms of $t$, the numbers $e^{dw}$ run through
all $v$th roots of $t^u$, because $u$ and $v$ are coprime. Choose $w$
with $e^{dw}=P(t)$, put $\ell_2=2w$, and let $\ell_1$ be a logarithm of
$X=t/(1+t)$. Then the first equation holds and the second holds up to
sign. Changing $\ell_1$ by $2\pi\ii$ changes this sign and does not
affect the first equation.

\begin{lem}\label{window}
If $K_d$ satisfies \eqref{V}, then $d=1,2$ or $3$.
\end{lem}
\begin{proof}
Any root of $f$ in the closed right half-plane is positive real. Indeed,
if $\Im t>0$ and $\Re t\ge0$, then $t/(1+t)\in\HH$ and $t^2$ lies in the
closure of $\HH$, so the corresponding solution has $\D(X)+\D(Y)>0$. For
$\Im t<0$ use complex conjugation.

Since there is nothing to prove for $d=3$, we assume $d\ne3$. If
$d<3/2$, we replace $f$ by
\[
 t^{3v}f(1/t)=P(t)^v-t^{3v-u},
\]
which corresponds to replacing $d$ by $3-d$. Inversion preserves the
sign of the real part, so the new polynomial has the same restriction
on its roots.
Renaming $3v-u$ as $u$, we may thus assume $d=u/v\ge3/2$.

Since $P$ decreases strictly on $(0,1)$ while $t^d$ increases, $f$ has a
unique root $r$ in $(0,1)$. It is simple, and $r>1/2$ because
$P(1/2)=3/8>2^{-3/2}\ge2^{-d}$. If $d<3$, there is exactly one further
positive root $R>1$, also simple. Indeed, $P(t)/t^d$ increases from zero
to infinity on $(1,\infty)$ because
\[
 \frac{tP'(t)}{P(t)}=\frac{2t}{t-1}+\frac{t}{t+1}>3.
\]
If $d>3$, there is no root in $(1,\infty)$, since $P(t)<t^3$ there.

Put $x=1/r\in(1,2)$, and let $y=1/R$ if $R$ exists and $y=0$ otherwise.
All roots of the polynomial
\[
 G(t)=\frac{f(t)}{(1-xt)(1-yt)}
     =1+g_1t+g_2t^2+\cdots
\]
lie in the open left half-plane, so its coefficients up to its degree
are strictly positive. A negative real root contributes a factor $1+at$
with $a>0$, and a pair of conjugate roots $\zeta,\bar\zeta$ a factor
$1-2\Re(1/\zeta)t+t^2/|\zeta|^2$ with positive coefficients.

For $d<3$ the degree of $G$ is $3v-2$, and for $d>3$ it is $u-1$.
In particular the linear coefficient exists. Since $u\ge2$, comparing
linear terms gives $0<g_1=x+y-v$, so $v\le2$.
If $v=2$, then $u\ge3$, and $g_1<y$ because $x<2$. The coefficient of
$t^2$ in $P(t)^2$ is $-1$, whence
\[
 g_2=-1+(x+y)g_1-xy<-1+y^2<0 .
\]
If $v=1$ and $d>3$, then $y=0$, and $P(r)=r^d<r^3$ gives $1-r-r^2<0$.
Comparison of quadratic terms gives $g_2=x^2-x-1<0$. In both cases $G$ has
degree at least two, so these are contradictions. Hence $v=1$ and
$d<3$, so $d=2$. Undoing the substitution $d\mapsto3-d$ proves the
lemma.
\end{proof}

\subsection{Completion of the classification}
We prove (ii)$\Rightarrow$(iii). If $A=\diag(s,t)$, we may fix one
coordinate of a solution at the positive real solution of its own
equation. Then \eqref{V} says that all solutions of the other equation
are real, and Lemma~\ref{rankone} gives $s,t\in\{1/2,1,2\}$. If $A$ is
not diagonal, Proposition~\ref{unit} shows that either $A\one=\one$, in
which case $A=R_a$ with $a>1/2$ by positive definiteness, or, after
interchanging the coordinates and possibly passing to $A^{-1}$,
$A=M(1,b,c)$ with $b\ne0$. In the latter case we apply
Lemma~\ref{coupling}. The case $(b,c)=(-1,2)$ gives $H_2^{-1}$, and
$b=-1/2$ gives $K_d$ with $d=4c-1$, so $d\in\{1,2,3\}$ by
Lemma~\ref{window}. If $b=1$, interchanging the coordinates gives $H_c$
with $c>1$, and then
\begin{equation}\label{hleaf}
 Y=\frac{1}{1+X},\qquad 1-X^2=e^{c\ell_1},\qquad
 \D(X)+\D(Y)=\tfrac12\D(X^2),
\end{equation}
where the last identity follows from the distribution relation
$\D(z^2)=2\D(z)+2\D(-z)$ and $\D(1/(1-z))=\D(z)$ \cite{Zag}. Every solution of
$1-e^w=e^{cw/2}$ gives a solution of \eqref{eqn} with $\ell_1=w/2$, and
$\ell_2$ any logarithm of $Y=(1+e^{w/2})^{-1}$. Here $X^2=e^w$.
Now \eqref{V}, Lemma~\ref{rankone} and $c>1$ give
$c/2\in\{1,2\}$.

We prove (iii)$\Rightarrow$(i) using only the five-term relation. In
$\PP(F)_{\Q}$ we have the standard identities
\begin{equation}\label{ident}
 [1-z]=[z^{-1}]=-[z],\qquad
 2[z]=[z^2]+2[z/(1+z)],\qquad [z^2]=2([z]+[-z]),
\end{equation}
whenever all arguments lie in $F\setminus\{0,1\}$.
Write $R(x,y)$ for the left side of the
five-term relation in Section~\ref{symbols} and put $h(z)=[z]+[1/z]$.
Adding $R(x,y)$ and $R(1/x,1/y)$ gives $h(x)-h(y)+h(y/x)=0$, and adding
the same relation with $x$ and $y$ interchanged gives $2h(y/x)=0$. Since
$F$ is infinite, any $z\ne0,1$ can be realized as $y/x$ with
$x,y\ne0,1$, proving $[1/z]=-[z]$. Next, $R(x,y)+R(1-x,1-y)=0$
shows that $[x]+[1-x]$ is a constant $\kappa$. The map $x\mapsto1/(1-x)$
has order three and changes $[x]$ by $-\kappa$, so $\kappa=0$. The
remaining two identities follow from
\[
 0=R(z,z^2)=2[z]-[z^2]-2[z/(1+z)],\qquad
 [z/(1+z)]=-[-z].
\]
In particular $[1/2]=0$, and if $z^2=1-z$, then $z/(1+z)=z^2$, so
$2[z]=3[z^2]=-3[z]$ and $5[z]=0$. This proves (i) for the diagonal
entries $1$ and $2$, and by complementation for $1/2$, hence for all
diagonal matrices on the list. For $R_a$, multiplying the two equations
gives $X+Y=1$, so $[X]+[Y]=0$. For $H_c$, \eqref{ident} and
\eqref{hleaf} give $[X]+[Y]=[X]+[-X]=[X^2]/2$, which vanishes because
$X^2$ solves the rank-one equation with exponent $c/2\in\{1,2\}$.
Finally, (i) for a matrix implies (i) for its inverse, since $X$ is
replaced by $1-X$.

For $K_d$ we have $t=X/(1-X)\in F$, and \eqref{ident} gives
$2([X]+[Y])=L(t)$ with $L(t)=2[t]+[t^2]$. For $d=3$, \eqref{cubic}
reads $t^2=1-t$, which was treated above. Since $P(1/t)=t^{-3}P(t)$ and
$L(1/t)=-L(t)$, the case $d=2$ follows from the case $d=1$. For $d=1$,
$t$ is a root of $f(t)=t^3-t^2-2t+1$. Put $g(t)=(t-1)/t$. Then
$g^3(t)=t$ and $f(g(t))=-f(t)/t^3$, so $g$ permutes the roots of $f$. On
these roots $-g(t)=1/(1-t^2)$, so $[g(t)]=[t]$ and $[-g(t)]=[t^2]$, and
therefore
\[
 L(g(t))=2[t]+2([t]+[t^2])=2L(t).
\]
Applying this three times gives $8L(t)=L(t)$, so $L(t)=0$ in
$\PP(F)_{\Q}$. All these identities hold over the field $F=\Q(X,Y)$
generated by the solution, hence also over $\overline\Q$ and $\C$. This
completes the proof of Theorem~\ref{class}.\qed

\section{Constructing the modular sums}\label{modular}
In this section we show that the shifts in Table~\ref{shifts} make the
Nahm sums modular. As in Section~\ref{intro}, $q=e^{2\pi\ii\tau}$, and
functions written without an argument are evaluated at $\tau$. We write
\[
 (x;q)_n=\prod_{j=0}^{n-1}(1-xq^j),\qquad
 (x_1,\ldots,x_l;q)_n=\prod_{i=1}^l(x_i;q)_n,\qquad
 J=(q;q)_\infty=q^{-1/24}\eta(\tau),
\]
with the obvious meaning for $n=\infty$. Besides the Jacobi triple
product and the $q$-Gauss summation we use Euler's two expansions
\cite{GR}
\begin{equation}\label{euler}
 (-z;q)_\infty=\sum_{n\ge0}\frac{q^{n(n-1)/2}z^n}{(q)_n},
 \qquad
 \frac1{(z;q)_\infty}=\sum_{n\ge0}\frac{z^n}{(q)_n}\quad(|z|<1).
\end{equation}
The Laurent series used below converge absolutely on
each circle $|z|=\rho$ in the indicated annulus.

\begin{table}[ht]
\centering
\caption{Shifts $B,C$ for which $F_{A,B,C}$ is modular. If the
coordinates are interchanged, so are the entries of $B$.}\label{shifts}
\renewcommand{\arraystretch}{1.16}
\begin{tabular}{@{}lcc@{}}
\toprule
$A$ &$B\T$& $C$\\\midrule
$\diag(s,t)$ &$(0,0)$&$c_s+c_t$\\
$R_a$ &$(0,0)$&$-1/24$\\
$H_2$ &$(0,1/2)$&$0$\\
$H_4$ &$(0,1/2)$&$1/120$\\
$H_2^{-1}$ &$(1/2,0)$&$1/24$\\
$H_4^{-1}$ &$(1/2,0)$&$1/120$\\
$K_1$ &$(0,0)$&$-5/84$\\
$K_2$ &$(0,0)$&$-3/56$\\
$K_3$ &$(0,0)$&$-1/20$\\
$K_1^{-1}$ &$(1,2)$&$17/42$\\
$K_2^{-1}$ &$(1/2,1)$&$25/168$\\
$K_3^{-1}$ &$(0,0)$&$-1/30$\\
\bottomrule
\end{tabular}
\par\smallskip
$c_{1/2}=-1/40,\quad c_1=-1/48,\quad c_2=-1/60$.
\end{table}

\subsection{Modular factors and rank one}\label{rankonesec}
Modularity will be read off from products of the following kind. For
$t=e^{2\pi\ii z}$ and integers $0<r<m$ write $J_m(t)=(t^m;t^m)_\infty$
and $J_{r,m}(t)=(t^r,t^{m-r},t^m;t^m)_\infty$. Then
\begin{equation}\label{jmod}
 t^{m/24}J_m(t)=\eta(mz),\qquad
 t^{(m-2r)^2/(8m)}J_{r,m}(t)
 =\sum_{k\in\Z}(-1)^k t^{(2mk+2r-m)^2/(8m)},
\end{equation}
the second identity being the triple product.

If $a,b\in\Q$, $a>0$, and $\chi$ is periodic on $\Z$, then
$\eta(\tau)^{-1}\sum_{n\in\Z}\chi(n)q^{a(n+b)^2}$ is modular.
Choose a multiple $M$ of the period with $aM^2,2aM,2aMb$
integral. Put $N=2aM^2$. Splitting $n$ modulo $M$ expresses the numerator
as a linear combination of the series
\[
 \vartheta_r(\tau)=\sum_{k\equiv r\bmod N}q^{k^2/(2N)},
 \qquad r\in\Z/N\Z,
\]
since $k=2aM(n+b)$ runs through one residue class modulo $N$ for each
class of $n$ modulo $M$. Write $\zeta=e^{\pi\ii/N}$. The classical
theta and eta transformations \cite{Mum,Ono} show that the
vector $(\vartheta_r/\eta)_r$ transforms under $\tau\mapsto-1/\tau$
and $\tau\mapsto\tau+1$ by the matrices
\[
 S=N^{-1/2}(\zeta^{-2rs})_{r,s},\qquad
 e^{-\pi\ii/12}D,\quad D=\diag(\zeta^{r^2})_r .
\]
Here $N$ is even. To see that the matrices generate a finite group,
let $Xe_r=e_{r+1}$ and $Ze_r=\zeta^{2r}e_r$ on the standard basis.
Both $S$ and $D$ normalize the finite group generated by $X,Z,\zeta I$.
Indeed $S$ conjugates $(X,Z)$ to $(Z^{-1},X)$, and $D$ conjugates it
to $(\zeta XZ,Z)$. A matrix commuting with $X$ and $Z$ is scalar, and
only finitely many scalars occur since the determinants of the generators
are roots of unity. The conjugation action thus has finite image and
finite kernel. The components have finite orbits and are meromorphic at
the cusps, since every transform has a Fourier expansion with only
finitely many negative powers of $q^{1/k}$ for some $k\ge1$.

Euler's pentagonal number identity gives
$\eta(m\tau)=\sum_{n\in\Z}(-1)^nq^{m(6n-1)^2/24}$. Thus either normalized
factor in \eqref{jmod} at $z=\tau$, divided by $\eta(\tau)$, is modular.
The same follows for any quotient with equally many such factors in
numerator and denominator, provided the denominator is not identically
zero. Replacing $\tau$ by $a\tau+b$ with
$a,b\in\Q$, $a>0$, preserves modularity of weight zero, since
conjugation by an element of $\mathrm{GL}_2^+(\Q)$ maps subgroups of
finite index of $\mathrm{SL}_2(\Z)$ to groups commensurable with
$\mathrm{SL}_2(\Z)$, and maps $\mathbb P^1(\Q)$ to itself. When we use
powers of $t=q^{1/2}$ or $t=-q^{1/2}$ in \eqref{jmod}, we take
$z=\tau/2$ or $z=(\tau+1)/2$, respectively.

Let $G(q)=\sum_{n\ge0}q^{n^2}/(q)_n$ and
$H(q)=\sum_{n\ge0}q^{n(n+1)}/(q)_n$. By the Rogers--Ramanujan
identities \cite[\S 7.1]{CGZ}, $G=J_{2,5}/J_1$ and $H=J_{1,5}/J_1$ with argument $q$, so
$q^{-1/60}G$ and $q^{11/60}H$ are modular. In rank one we need the
functions
\begin{equation}\label{rankoneforms}
 f_s=F_{s,0,c_s}\quad(s=1/2,1,2),\qquad
 f'_r=F_{r,1/2,c'_r}\quad(r=1/2,1),
 \qquad c'_{1/2}=1/40,\quad c'_1=1/24 ,
\end{equation}
where a number stands for the corresponding $1\times1$ matrix and the
constants $c_s$ are those of Table~\ref{shifts}. In particular
$f_2=q^{-1/60}G(q)$. For $s=1$, Euler's identities express the two
sums before the constant shifts as the products
\begin{equation}\label{etafactors}
 (-q^{1/2};q)_\infty=q^{1/48}
 \frac{\eta(\tau)^2}{\eta(2\tau)\eta(\tau/2)},\qquad
 (-q;q)_\infty=q^{-1/24}\frac{\eta(2\tau)}{\eta(\tau)} .
\end{equation}
For $s=1/2$ we split the sums into their even and odd parts and use four
identities of Rogers, recorded in
\cite[(2.20.1)--(2.20.3), (2.20.5)]{MSZ}. With
$D=(q;q^2)_\infty=q^{1/24}\eta(\tau)/\eta(2\tau)$ they give
\begin{equation}\label{half}
 \begin{aligned}
 D F_{1/2,0,0}&=G(q^4)+q^{1/4}H(-q),\\
 D F_{1/2,1/2,0}&=G(-q)+q^{3/4}H(q^4).
 \end{aligned}
\end{equation}
For instance, the first line combines the identities for the sums with
numerators $q^{n^2}$ and $q^{n(n+1)}$ and denominators $(q)_{2n}$ and
$(q)_{2n+1}$. The factor $q^{1/4}$ comes from the odd part. After
division by $D$, the two shifts required in the first line are
$1/24-4/60=1/24+11/60-1/4=-1/40$. In the second line they are
$1/24-1/60=1/24+44/60-3/4=1/40$. Evaluating $G$ or $H$ at $-q$
amounts to translating $\tau$ by $1/2$, up to a constant phase after
normalization. Thus all five functions in \eqref{rankoneforms} are
modular. In particular
$F_{\diag(s,t),0,c_s+c_t}=f_sf_t$ is modular.

\subsection{The matrices \texorpdfstring{$R_a$, $H_c$ and $H_c^{-1}$}{R\_a, H\_c and their inverses}}
For the family $R_a$ in \cite[Table~2]{Zag} the quadratic exponent is
$ij+a(i-j)^2/2$. For fixed $k=i-j$
put $n=\min(i,j)$, so that $ij=n(n+|k|)$, and use the Durfee rectangle
identity
\[
 \sum_{n\ge0}\frac{q^{n(n+|k|)}}{(q)_n(q)_{n+|k|}}=\frac1J .
\]
Indeed, remove the largest rectangle with $n$ rows and $n+|k|$ columns
from a partition. The parts to the right and below give independent
partitions with at most $n$ rows and at most $n+|k|$ columns,
respectively. We obtain
\[
 F_{R_a,0,-1/24}=\frac{\sum_{k\in\Z}q^{ak^2/2}}{\eta(\tau)}.
\]

For $H_c$ with $c=2,4$ and $B=(0,1/2)\T$, summing over the second index
with the first index $i$ fixed gives $(-q^{i+1};q)_\infty$ by
\eqref{euler}, and $(-q^{i+1};q)_\infty/(q)_i=(-q;q)_\infty/(q^2;q^2)_i$.
Hence, by \eqref{etafactors},
\begin{equation}\label{forwardH}
 F_{H_c,(0,1/2)\T,\,2c_{c/2}+1/24}
  =\frac{\eta(2\tau)}{\eta(\tau)}f_{c/2}(2\tau).
\end{equation}

For $H_c^{-1}$ the quadratic exponent is $(i-j)^2/(2(c-1))+j^2/2$. For
$0<|z|<1$, Euler's formulas give
\[
 F_{H_c^{-1},(1/2,0)\T,0}
 =\CT_z\left[\left(\sum_{\nu\in\Z}q^{\nu^2/(2(c-1))}z^{-\nu}\right)
       \frac{(-q^{1/2}/z;q)_\infty}{(q^{1/2}z;q)_\infty}\right],
\]
where $\CT_z$ denotes the constant term in $z$. By the triple product
the quotient on the right equals
$\sum_{k\in\Z}q^{k^2/2}z^k/\bigl(J(qz^2;q^2)_\infty\bigr)$. Put $r=2/c$
and $\lambda=1/(2-r)$. Expanding $1/(qz^2;q^2)_\infty$ by \eqref{euler}
and taking the constant term forces $\nu=k+2n$, and completing the
square,
\[
 \frac{(k+2n)^2}{2(c-1)}+\frac{k^2}{2}+n
 =\lambda(k+rn)^2+rn^2+n,
\]
we obtain
\begin{equation}\label{inverseH}
 F_{H_c^{-1},(1/2,0)\T,0}
 =\frac1J\sum_{n\ge0}\frac{q^{rn^2+n}}{(q^2;q^2)_n}
              \sum_{k\in\Z}q^{\lambda(k+rn)^2}.
\end{equation}
Here $\sum_n q^{rn^2+n}/(q^2;q^2)_n=F_{r,1/2,0}(2\tau)$. For $r=1$ the
theta series does not depend on $n$. For $r=1/2$ it depends only on the
parity of $n$, and we split $f'_{1/2}(\sigma)$ accordingly before
setting $\sigma=2\tau$. The exponent $n^2/4+n/2$ is an integer for even
$n$ and is congruent to $3/4$ modulo one for odd $n$. In general, if $f$
is modular with shift $C$ and all its exponents before the shift lie in
$h^{-1}\Z$, then the part of $f$ whose exponents before the shift are
congruent to $u\in h^{-1}\Z$ modulo one is, including the shift,
\begin{equation}\label{project}
 \frac1h\sum_{l=0}^{h-1}e^{-2\pi\ii l(C+u)}f(\sigma+l),
\end{equation}
and this is again modular. Dividing each theta series by $\eta(\tau)$,
we conclude from \eqref{inverseH} that $F_{H_c^{-1},(1/2,0)\T,C}$ is
modular for $C=2c'_r-1/24$, as stated in Table~\ref{shifts}.

\subsection{The matrices \texorpdfstring{$K_1$, $K_2$ and $K_3$}{K\_1, K\_2 and K\_3}}
For $e=1,2,3$ write $F_{K_e,0,0}=P_e+Q_e$, where $P_e$ and $Q_e$ collect
the terms with even and odd second index $j$, respectively. For fixed
$j$, \eqref{euler} gives
\[
 \sum_{i\ge0}\frac{q^{(i^2-ij)/2}}{(q)_i}
 =(-q^{(1-j)/2};q)_\infty ,
\]
which equals $q^{-n^2/2}(-q^{1/2};q)_n(-q^{1/2};q)_\infty$ for $j=2n$
and $2q^{-n(n+1)/2}(-q;q)_n(-q;q)_\infty$ for $j=2n+1$. After
cancellation we obtain
\begin{equation}\label{evenoddsums}
\begin{aligned}
 P_e&=(-q^{1/2};q)_\infty U_e,&
 U_e&=\sum_{n\ge0}\frac{q^{en^2/2}}
       {(q^{1/2};q)_n(q^2;q^2)_n},\\
 Q_e&=2q^{(e+1)/8}(-q;q)_\infty V_e,&
 V_e&=\sum_{n\ge0}\frac{q^{en(n+1)/2}}
       {(q;q)_n(q;q^2)_{n+1}} .
\end{aligned}
\end{equation}

For odd $j$ the terms with even $i$ and those with odd $i$ have the same
sum, since
\begin{equation}\label{parity}
 \sum_{i\ge0}(-1)^i\frac{q^{(i^2-ij)/2}}{(q)_i}
 =(q^{(1-j)/2};q)_\infty=0 .
\end{equation}
For $e=3$ the quadratic form is symmetric in $i$ and $j$, and for even
$j$ the summand acquires the factor $(-1)^i$ under $\tau\mapsto\tau+1$.
Therefore $P_3(\tau)-P_3(\tau+1)$ is twice the sum of the terms with $i$ odd
and $j$ even. By symmetry this is twice the sum of the terms with $i$
even and $j$ odd, which equals $Q_3$ by \eqref{parity}. Thus
\begin{equation}\label{p3}
 Q_3(\tau)=P_3(\tau)-P_3(\tau+1).
\end{equation}

Table~\ref{slater} records the single-sum identities in the form used
by Wang \cite{Wa}. The second column gives the entry in Slater's list
\cite{Slater} as numbered by Wang and, in parentheses, the equation
number in the third arXiv version of \cite{Wa}. All functions $J$ in a row have argument $t$, and the
last column gives the exponent $\mu$ for which $q^\mu$ times the sum in
the first column is modular.
\begin{table}[ht]
\centering
\caption{Single-sum identities for the cubic family.}\label{slater}
\renewcommand{\arraystretch}{1.5}
\begin{tabular}{@{}ccclc@{}}
\toprule
Sum & Reference & $t$ & Product & $\mu$\\
\midrule
$U_1$ & 117 (2.18) & $q^{1/2}$ &
$\dfrac{J_2J_{14}J_{3,28}J_{11,28}}{J_1J_{28}J_{4,28}J_{12,28}}$ & $-13/336$ \\
$U_2$ & 33 (2.7) & $-q^{1/2}$ &
$\dfrac{J_{3,7}}{J_2}$ & $-11/336$ \\
$U_3$ & 19 (2.4) & $-q^{1/2}$ &
$\dfrac{J_{2,5}}{J_2}$ & $-7/240$ \\
$V_1$ & 80 (2.14) & $q$ &
$\dfrac{J_2J_{14}^3}{J_1J_{1,14}J_{4,14}J_{6,14}}$ & $25/168$ \\
$V_2$ & 60 (1.6) & $q$ &
$\dfrac{J_{4,14}}{J_1}$ & $47/168$ \\
\bottomrule
\end{tabular}
\end{table}

For $U_1$ take the second sum in \cite[(2.18)]{Wa} at $t=q^{1/2}$.
For $U_2$ take the first sum in \cite[(2.7)]{Wa} at $t=-q^{1/2}$ and use
\[
 \frac{(-q^{1/2};q)_n}{(q)_{2n}}
 =\frac{1}{(q^{1/2};q)_n(q^2;q^2)_n}.
\]
For $U_3$ the same choice of $t$ gives $(-1)^nt^{3n^2}=q^{3n^2/2}$. The last two rows use
$(-q;q)_n/(q)_{2n+1}=1/\bigl((q)_n(q;q^2)_{n+1}\bigr)$. The exponents
$\mu$ follow from \eqref{jmod}. For instance, for $U_1$ we get
\[
 \frac12\left(\frac{2+14-1-28}{24}
 +\frac{22^2+6^2-20^2-4^2}{224}\right)=-\frac{13}{336}.
\]
By \eqref{etafactors} and \eqref{evenoddsums}, the corresponding
exponents for $P_e$ and $Q_e$ are $\mu(U_e)-1/48$ and
$\mu(V_e)-(e+1)/8+1/24$. For $e=1,2$ these agree. For $e=3$ we use
\eqref{p3} instead. Thus $q^{C_e}P_e$ and $q^{C_e}Q_e$ are modular,
where
\begin{equation}\label{ce}
 C_1=-5/84,\qquad C_2=-3/56,\qquad C_3=-1/20 ,
\end{equation}
and hence so is $F_{K_e,0,C_e}$.

\subsection{The inverses \texorpdfstring{$K_1^{-1}$ and $K_2^{-1}$}{of K\_1 and K\_2}}\label{complementary}
The reciprocity $P(1/t)=t^{-3}P(t)$ interchanges $d$ and $3-d$ in
Section~\ref{scalarsec}. Its counterpart for the Nahm sums involves a
parity decomposition and unary theta series. For a related construction
in which a change of rank preserves the Nahm sum and implements the
five-term relation on Bloch classes, see Storzer
\cite[Proposition~3.4.1 and Corollary~3.4.2]{St}. Put
\[
 \Theta_d(x)=\sum_{m\in\Z}q^{2(m+x)^2/d}.
\]
\begin{prop}\label{transfer}
For $d=1,2$ and $e=3-d$, one has
\begin{equation}\label{transferformula}
\begin{aligned}
 2Jq^{1/(2d)}F_{K_d^{-1},(1,2)\T/d,0}
 ={}& \Theta_d(1/2)\bigl(P_e(\tau)+P_e(\tau+1)\bigr)\\
 &+\Theta_d(0)\bigl(P_e(\tau)-P_e(\tau+1)\bigr)\\
 &-\bigl(\Theta_d(d/4)+\Theta_d(d/4+1/2)\bigr)Q_e(\tau).
\end{aligned}
\end{equation}
\end{prop}
\begin{proof}
The quadratic exponent for $K_d^{-1}$ is $i^2/2+(i+2m)^2/(2d)$, where
$m$ denotes the second index. For every integer $m$, Euler's expansion
gives
\begin{equation}\label{bilateral}
 \sum_{j\ge0}\frac{(-1)^j q^{j(j+1)/2+mj}}{(q)_j}
 =(q^{m+1};q)_\infty
 =\begin{cases}J/(q)_m,&m\ge0,\\0,&m<0.\end{cases}
\end{equation}
Using this for $1/(q)_m$, we may let $m$ run over all of $\Z$. In the
resulting triple sum the exponent of $q$, including the factor
$q^{1/(2d)}$, is
\begin{align*}
 &\frac{i^2}{2}+\frac{(i+2m+1)^2}{2d}+\frac{j(j+1)}{2}+mj\\
 &\qquad =
 \frac{i^2-ij}{2}+\frac{(e+1)j^2}{8}
 +\frac{2}{d}\left(m+\frac{i+1}{2}+\frac{dj}{4}\right)^2.
\end{align*}
Since $e>0$, this is a positive definite quadratic form in $(i,j,m)$ up
to a translation, so the triple sum converges absolutely. Summing over
$m$ first gives
\begin{equation}\label{transinter}
 J q^{1/(2d)}F_{K_d^{-1},(1,2)\T/d,0}
 =\sum_{i,j\ge0}\frac{(-1)^j q^{(i^2-ij)/2+(e+1)j^2/8}}{(q)_i(q)_j}
 \Theta_d\left(\frac{i+1}{2}+\frac{dj}{4}\right).
\end{equation}
Note that $\Theta_d(x)$ depends only on $x$ modulo one. For $j=2n$ the
summand of $P_e$ acquires the sign $(-1)^{i+dn}$ under
$\tau\mapsto\tau+1$, since $e+1=4-d$, and the argument of $\Theta_d$ is
$1/2$ modulo one when this sign is $+1$ and $0$ when it is $-1$. For
$j=2n+1$ the terms with $i$ even and with $i$ odd have the arguments
$d/4$ and $d/4+1/2$ modulo one, in an order depending on $n$. By
\eqref{parity} the two groups of terms, without the theta factors, have
the same sum. Taking the sign $(-1)^j$ into account, we obtain
\eqref{transferformula}.
\end{proof}

Each quotient $\Theta_d(x)/\eta(\tau)$ occurring in
\eqref{transferformula} is modular, and so is
$q^{C_e}P_e(\tau+1)=e^{-2\pi\ii C_e}(q^{C_e}P_e)(\tau+1)$. Hence
$F_{K_d^{-1},(1,2)\T/d,\,C}$ is modular for $C=C_e-1/24+1/(2d)$, which
is $17/42$ for $d=1$ and $25/168$ for $d=2$.

\subsection{The inverse \texorpdfstring{$K_3^{-1}$}{of K\_3}}
For $d=3$ we would have $e=0$, and the quadratic form in the proof of
Proposition~\ref{transfer} is no longer positive definite. Cao, Rosengren and Wang
\cite[Theorem~1.2]{CRW} relate this case to $H_4^{-1}$ by the
identity $S_2(q)=(-q^3;q^3)_\infty S_4(q)$ in their notation.
We give the derivation with their variable replaced by $q^{1/3}$.
For $a_k=q^{k^2/6+k/2}$ the specialization of their transformation
\cite[(1.8)]{CRW} is
\begin{equation}\label{crw}
 \sum_{i,j\ge0}\frac{a_{i-j}q^{j(j+1)/2}}{(q)_i(q)_j}
 =(-q;q)_\infty\sum_{i,j\ge0}
 \frac{a_{i-j}q^{j(j+1)/2+ij}}{(q)_i(q^2;q^2)_j}.
\end{equation}
First replace $a_{i-j}$ by $z^{i-j}$, where
$0<|z|<1$. The left side becomes $(-q/z;q)_\infty/(z;q)_\infty$, and
summing first over $i$ on the right gives the same function, by
\[
 \sum_{j\ge0}\frac{(z;q)_j q^{j(j+1)/2}z^{-j}}
 {(q;q)_j(-q;q)_j}=\frac{(-q/z;q)_\infty}{(-q;q)_\infty}.
\]
This is the $q$-Gauss formula \cite{GR} with numerator parameters $z$ and $b$ and
denominator parameter $-q$, in the limit $b\to\infty$. To justify the
termwise limit, fix $z$ and choose $L,B$ with
$|q|(|q|^L+B^{-1})/|z|<1/2$. In the product $(b;q)_j(-q/(zb))^j$, every
factor with index $l\ge L$ has modulus $|q|\,|q^l-1/b|/|z|<1/2$ for
$|b|\ge B$, and the remaining factors, as well as the other finite
products in the summand, are bounded uniformly in $b$. So the terms have
a geometric majorant.

Now compare the coefficients of $z^k$ on both sides, multiply them by
$a_k$ and sum over $k$. This gives \eqref{crw}, since both resulting
double sums converge absolutely. Indeed, the exponents of $q$ are
$(i-j)^2/6+j^2/2+i/2$ on the left and $(i+2j)^2/6+i/2$ on the right,
and both grow quadratically for $i,j\ge0$.

The left side of \eqref{crw} is $F_{H_4^{-1},(1/2,0)\T,0}$. With
$\mathcal H(z)=\sum_{k\in\Z}q^{k^2/6}z^{-k}$, the double sum on the
right of \eqref{crw} is
\begin{equation}\label{lastct}
 \CT_z \frac{\mathcal H(z)}
 {(z^2;q^2)_\infty(q^{1/2}z;q)_\infty}
 =\CT_z\frac{\mathcal H(z)(-q^{1/2}z;q)_\infty}{(z^2;q)_\infty}
 =F_{K_3^{-1},0,0}.
\end{equation}
Here the first equality uses $(z^2;q)_\infty=(z^2;q^2)_\infty
(q^{1/2}z,-q^{1/2}z;q)_\infty$, and the last one is Euler's expansion.
By \eqref{etafactors} we conclude that
\[
 F_{K_3^{-1},0,-1/30}=
 \frac{\eta(\tau)}{\eta(2\tau)} F_{H_4^{-1},(1/2,0)\T,1/120},
\]
and the right side is modular by the case $c=4$ of \eqref{inverseH}.

\begin{proof}[Proof of Theorem~\ref{suff}]
By Section~\ref{symbols} the hypothesis implies \eqref{V}, so by
Theorem~\ref{class} the matrix $A$ occurs in Table~\ref{shifts} up to
interchanging the coordinates. We have shown that the corresponding
$F_{A,B,C}$ is modular in each case. It is not identically zero, being
positive on the positive imaginary axis.
\end{proof}

\end{document}